\documentclass[a4paper,fleqn]{cas-sc}

\usepackage[authoryear,longnamesfirst]{natbib}
\usepackage{amssymb}
\usepackage{amsfonts} \usepackage{amssymb,amsmath,amsthm} 

\newdefinition{remark}{Remark}
\newdefinition{corollary}{Corollary}
\newdefinition{proposition}{Proposition}
\newdefinition{example}{Example}
\newdefinition{lemma}{Lemma}

\def\tsc#1{\csdef{#1}{\textsc{\lowercase{#1}}\xspace}}
\tsc{WGM}
\tsc{QE}
\tsc{EP}
\tsc{PMS}
\tsc{BEC}
\tsc{DE}

\begin{document}
\let\WriteBookmarks\relax
\def\floatpagepagefraction{1}
\def\textpagefraction{.001}
\shorttitle{Tropical Approximation Framework}
\shortauthors{I. Kordonis, P. Maragos}

\title [mode = title]{A Tropical Linear Approximation Framework and the Tropical Inversion Problem}                      
\tnotemark[1]

\tnotetext[1]{This project is funded by the European Union under Horizon Europe (grant No. 101136568 - HERON).
\newline
    \includegraphics[width=0.2\textwidth]{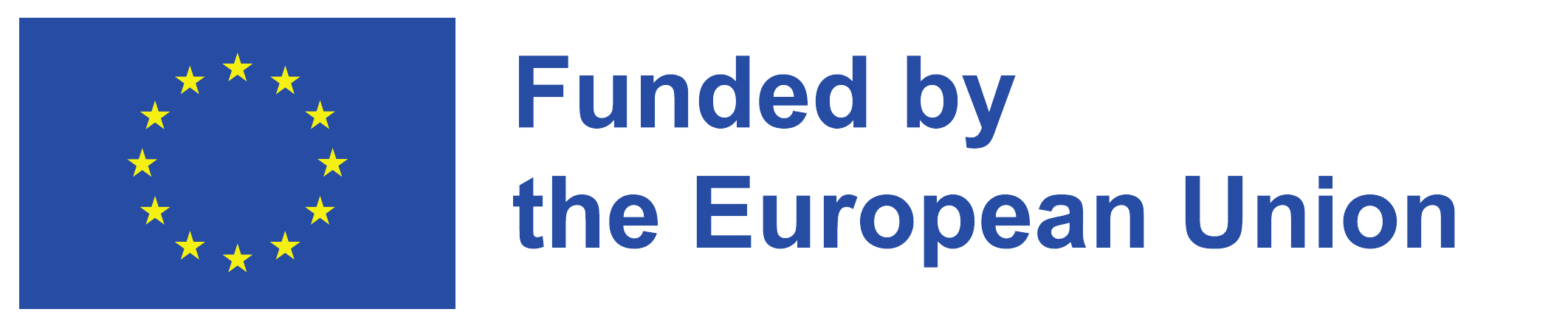}\newline
A preliminary part of this work was also supported by Hellenic Foundation for Research
and Innovation (H.F.R.I.) under the “2nd Call for H.F.R.I. Research Projects to
support Faculty Members \& Researchers” (Project Number:2656, Acronym:
TROGEMAL).}


\author[1,2]{Ioannis Kordonis}
\cormark[1]
\ead{kordonis@central.ntua.gr}

\affiliation[1]{organization={National Technical University of Athens},
                addressline={9, Iroon Polytechniou St}, 
                city={Athens},
                postcode={ 157 72}, 
                country={Greece}}

\author[2,1]{Petros Maragos}
\ead{petros.maragos@athenarc.gr}

\credit{Data curation, Writing - Original draft preparation}

\affiliation[2]{organization={HERON - Hellenic Robotics Center of Excellence, Athena
Research Center, Greece},
                addressline={Egialias 48, Marousi }, 
                postcode={151 25}, 
                city={Athens},
                country={Greece}}

\cortext[cor1]{Corresponding author}


\begin{abstract}
This paper presents a unified framework for several approximation problems involving data described by tropical mappings, viewed as vectors of tropical polynomials. At the center of the framework is the Tropical Inversion Problem (TIP). We first derive necessary conditions for exact solvability and identify several classes for which sufficient conditions can be established. We then show that a number of important problems can be reduced to TIP, including Bellman equations arising in dynamic programming, Tropical Matrix Factorization (TMF), and convex piecewise-linear fitting. 

After establishing that TIP is NP-hard, we develop several algorithms for approximate inversion. Numerical examples illustrate the theoretical results and the behavior of the proposed methods. Finally, we present some applications in latent road-network state estimation from noisy shortest-path measurements and recommendation systems. 
 
\end{abstract}



\begin{keywords}
tropical algebra\sep tropical linear approximation\sep tropical inversion\sep piecewise-linear mappings\sep solvability conditions\sep tropical machine learning \sep tropical matrix factorization
\end{keywords}

\maketitle

\section{Introduction}

Tropical geometry is a research field combining ideas and methods from
max-plus algebra (e.g.,~\cite{butkovivc2010max}) with algebraic geometry
(see, e.g.,~\cite{maclagan2009introduction}). In recent years, tropical methods have
attracted increasing interest in machine learning and data analysis.
Applications include the analysis and simplification of piecewise-linear
neural networks, piecewise-linear fitting, and the modeling of
probabilistic graphical models. For a review and some recent results,
see~\cite{maragos2021tropical}.

The underlying algebra for tropical geometry, commonly referred to as
max-plus algebra, involves two operations. In place of ordinary
addition it uses maximization, while ordinary addition plays the role
of multiplication. This structure naturally leads to mappings whose
components are maxima of affine functions and hence to piecewise-linear
models with an explicit combinatorial and polyhedral structure.

This paper presents a unified formulation for a set of approximation
problems arising in diverse research fields, putting them in a tropical
framework. The formulation involves mixed tropical-linear mappings of
the form
\[
F(\mathbf x)
=
\mathbf A_T\boxplus(\mathbf A_L\mathbf x),
\]
where $\boxplus$ describes the max-plus matrix multiplication. That is, an ordinary linear map followed by a map that is linear in the
max-plus algebra.

We focus on a problem, called the \emph{Tropical Inversion Problem}
(TIP), where we search for the input of a given tropical mapping from
its output, either exactly or approximately. Despite its simple
formulation, TIP generalizes several interesting and diverse problems,
including
\begin{enumerate}
    \item the approximate solution of max-plus equations,
    \item Bellman's equation from reinforcement learning and optimal control,
    \item Tropical Matrix Factorization (TMF), and
    \item convex piecewise-linear fitting.
\end{enumerate}

\subsection{Related Work}

The max-plus regression problem searches for a vector that approximately
satisfies a set of max-plus linear equations. This problem was solved
for the infinity norm in~\cite{cuninghame2012minimax}; see also~\cite{butkovivc2010max}.
\cite{maragos2017dynamical} generalized these ideas to max-$\star$ operations
in weighted lattices, where $\star$ denotes a binary operation.
The Euclidean-norm problem was studied in~\cite{hook2017linear}.
A related problem, in which one searches for a tropical hyperplane that
best fits a set of data, was considered in~\cite{akian2021tropical}.

TIP generalizes max-plus regression in the sense that, instead of
searching for a vector approximately satisfying a set of purely
max-plus linear equations, we consider the mixed system
\[
\mathbf A_T\boxplus(\mathbf A_L\mathbf x)
\simeq
\mathbf y.
\]
Another related class of problems is convex piecewise-linear fitting,
that is, the problem of determining a convex piecewise-linear function
that best approximates a set of data. This problem dates back at least
to~\cite{afriat1967construction}. \cite{magnani2009convex} proposed a nonconvex parametric
formulation together with an approximate algorithm alternating between
data partitioning and linear regression, while a more flexible
partitioning scheme was proposed in~\cite{hannah2013multivariate}.

\cite{maragos2019tropical,maragos2020multivariate} apply max-plus regression ideas to convex
piecewise-linear fitting, also referred to as tropical regression.
These approaches first estimate the slopes of the affine pieces and
then, with the slopes fixed, reduce the remaining problem to a
max-plus regression problem. Sparse solutions to max-plus regression,
with applications to neural-network pruning, were studied
in~\cite{tsilivis2020sparse}, while tropical rational regression with known slopes
was considered in~\cite{dunbaralternating}. As shown in this paper, convex
piecewise-linear fitting can be formulated as a special case of TIP.

Another related problem is Tropical Matrix Factorization, where a given
matrix is approximated by a max-plus product of two matrices of
prescribed dimensions. Early applications of TMF include state-space
realization of max-plus systems~\cite{de1997matrix}. Approximation algorithms
were subsequently developed and extended in
\cite{omanovic2020application,omanovic2021sparse,omanovic2022faststmf}, with applications to data mining.
A closely related algorithm was proposed in~\cite{hook2017min}, while
gradient-based methods were presented in~\cite{KorMarConf}. Algorithms for
approximate sub-tropical matrix factorization over the max-product
semiring were proposed in~\cite{karaev2016cancer,karaev2016capricorn,karaev2018latitude}. We show that TMF
is also a special case of TIP.

TIP can also be stated as the approximate solution of a system of
tropical polynomial equations. Exact solutions of tropical equations
and inequalities were studied in a series of works already in the mid 1990s,
including formulations based on extensions of the linear
complementarity problem~\cite{de1996method,de1995minimal,de1995extended}. The present work is closely related to these studies.
We use the representation $\mathbf F( \mathbf x)=\mathbf A_T\boxplus(\mathbf A_L \mathbf x)$ to study
how an ordinary linear subspace intersects the solution set
of a max-plus system. Our emphasis is on geometric and
probabilistic conditions for exact solvability, quantitative
bounds for approximate inversion, and algorithms that exploit
the face and linearity-region structures of the problem.
Another related work in this direction is \cite{buchinskiy2024complexity}, which studies  a special class of one-sided quadratic tropical systems arising in tropical cryptography. They prove NP-completeness and investigate generic-case solvability, showing that under suitable asymptotic regimes, solvable instances have density zero.

From a machine-learning perspective, the mixed tropical-linear model
is also closely related to max-affine and piecewise-linear models.
Functions of the form
\[
f(\mathbf x)
=
\max_j\{\mathbf c_j^\top\mathbf x+d_j\}
\]
arise naturally in convex regression, tropical regression, and
piecewise-linear learning architectures. In the present framework, the
affine slopes are generated through the shared ordinary linear map
\(\mathbf x\mapsto\mathbf A_L\mathbf x\), while the max-plus matrix \(\mathbf A_T\) couples
multiple output coordinates within a common model.

\subsection{Contributions}
The contributions of this work are as follows.

First, we formulate the Tropical Inversion Problem within a
mixed tropical-linear framework and give explicit reductions
from Bellman equations, convex piecewise-linear fitting, and
tropical matrix factorization.

Second, we characterize exact inversion through intersections
of an ordinary linear subspace with polyhedral faces of a
max-plus solution set. This characterization leads to necessary
conditions, geometric sufficient conditions, and an exact
face-enumeration algorithm.

Third, we derive probability bounds for exact solvability
when the intermediate subspace is uniformly distributed. We also obtain
an upper bound on the optimal $\ell_\infty$ approximation error
in terms of distances to translated solution faces, and identify
conditions under which the constrained and unconstrained
optimal errors coincide.

Fourth, we establish exact and approximate solvability criteria
when the intermediate subspace is a majorizing vector
sublattice.

Finally, we establish computational hardness through reductions
from known problems, develop a global region-enumeration solver
and inexpensive approximation methods, and evaluate their
behavior numerically.

\section{Notation and Preliminaries}

We work over the max-plus semiring
\[
\mathbb{R}_{\max} := \mathbb{R}\cup\{-\infty\},
\]
equipped with the operations
\[
a \vee b := \max\{a,b\},
\qquad
a \boxplus b := a+b.
\]

For a matrix \(\mathbf{A}\in\mathbb{R}_{\max}^{m\times p}\) and a vector
\(\mathbf{x}\in\mathbb{R}_{\max}^{p}\), the max-plus matrix-vector product is defined
componentwise as
\[
[\mathbf{A}\boxplus \mathbf{x}]_i
:=
\max_{j=1,\ldots,p}\{A_{ij}+x_j\}.
\]

Similarly, for matrices
\(\mathbf{A}\in\mathbb{R}_{\max}^{m\times p}\) and
\(\mathbf{B}\in\mathbb{R}_{\max}^{p\times n}\), we define
\[
[\mathbf{A}\boxplus \mathbf{B}]_{ij}
:=
\max_{\ell=1,\ldots,p}\{A_{i\ell}+B_{\ell j}\}.
\]

We also use the dual tropical (i.e., min--plus) matrix-vector product 
\[
[\mathbf{A}\boxplus' \mathbf{x}]_i
:=
\min_{j}\{A_{ij}+x_j\}.
\]

For a max-plus matrix \(\mathbf{A}\), we define its conjugate matrix as
\[
\mathbf{A}^\star := -\mathbf{A}^\top.
\]
The conjugate matrix entries belong to the dual min-plus semiring $(\mathbb R_{\min},\wedge,+)$, where $\mathbb R_{\min}=\mathbb R\cup \{\infty\}$ and $a\wedge b=\min(a,b)$. 

Throughout the paper, we consider \emph{tropical mappings} obtained by composing an ordinary
linear map with a max-plus linear map. Given
\[
\mathbf{A}_L\in\mathbb{R}^{m\times p},
\qquad
\mathbf{A}_T\in\mathbb{R}_{\max}^{n\times m},
\]
we define
\[
F:\mathbb{R}^{p}\to\mathbb{R}^{n},
\qquad
F(\mathbf{x})
=
\mathbf{A}_T\boxplus(\mathbf{A}_L\mathbf{x}).
\]

Each component of \(F\) is a convex piecewise-affine function, and therefore
\(F\) is a tropical mapping.

\subsection{Lattice-Theoretic Preliminaries}
\label{Lattice_TH_sect}

The space \(\mathbb{R}^{m}\) is equipped with the usual componentwise partial
order,
\[
\mathbf{u}\leq \mathbf{v}
\quad\Longleftrightarrow\quad
u_i\leq v_i,
\qquad i=1,\ldots,m.
\]

With this order \(\mathbb{R}^{m}\) becomes a  lattice, that is for each pair of elements $\mathbf z_1,\mathbf z_2$ there is a supremum $\mathbf z_1\vee\mathbf z_2$ and an infimum $\mathbf z_1\wedge  \mathbf z_2$ defined as coordinate-wise maximum and minimum (\cite{maragos2017dynamical}). 

Whenever necessary, we restrict the same order to a linear subspace
 \(V\), that for  $\mathbf z_1,\mathbf z_2\in V$
we say that $\mathbf z_1\leq_V \mathbf z_2 $ 
iff   $\mathbf z_1\leq_{\mathbb R^m} \mathbf z_2 $. 
But in general $V$ is not a lattice. A linear subspace \(V\subseteq\mathbb R^m\) is called a \emph{vector sublattice} (\cite{aliprantis2007cones})
 if it is closed under the ambient componentwise lattice
operations, i.e.,
\[
\mathbf z_1,\mathbf z_2\in V
\quad\Longrightarrow\quad
\mathbf z_1\vee\mathbf z_2,\,
\mathbf z_1\wedge\mathbf z_2\in V.
\]
Equivalently, in finite dimensions, \(V\) admits a basis of nonnegative
vectors with pairwise disjoint supports; see, e.g.,
\cite{katsikis2012computation}. Particularly, there are basis vectors $\mathbf q_1,\dots,\mathbf q_d$, with nonnegative coordinates such that for each coordinate vector $\mathbf e_j$ it holds $\mathbf e_j^T \mathbf q_i\neq 0$, for at most one $i$. 

\begin{figure} 
    \centering
    \includegraphics[width=0.8\textwidth]{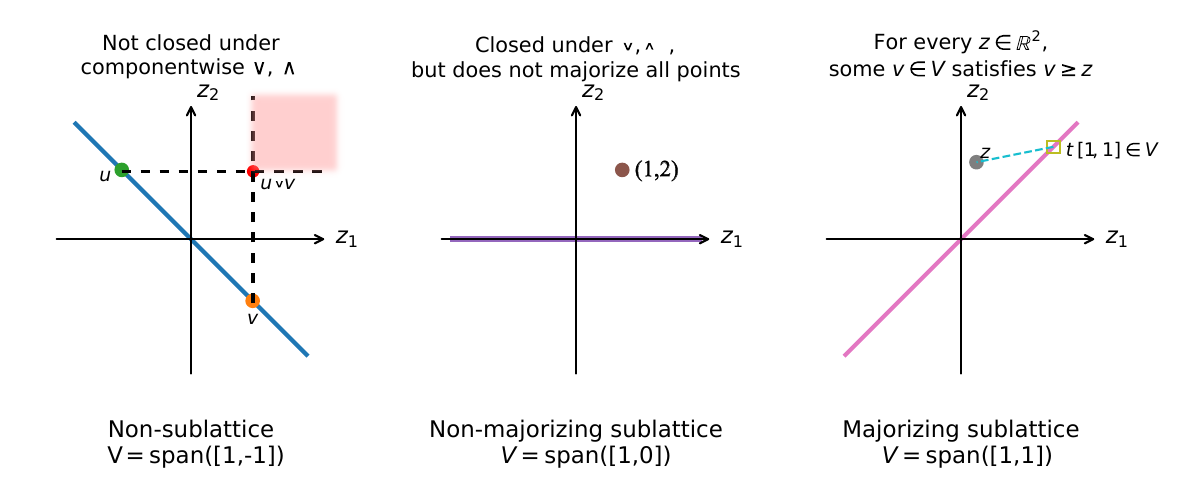}
    \caption{Examples of linear subspaces of $\mathbb R^2$. The left figure shows the linear subspace $V=\text{span}([1,-1])$ which is not closed under pointwise suprema and infima, for example, the supremum of points $u,v$ does not belong to the linear subspace. Furthermore, there is no point in $V$ greater than or equal to both $u$ and $v$. The middle plot shows linear subspace $V=\text{span}([1,0])$ which is a sublattice but it is not majorizing, since, for example, there is no point that majorizes $(1,2)$. The right figure shows that $V=\text{span}([1,1])$ is a majorizing sublattice. 
Indeed, for every point $\mathbf z\in\mathbb R^2$, with $\mathbf z=(z_1,z_2)$ it holds 
$\mathbf z' = (z_1\vee z_2,z_1\vee z_2)\in V$ 
and $\mathbf z'\geq \mathbf z$.
}
    \label{fig:Sublattices}
\end{figure}

A linear subspace \(V\subseteq\mathbb R^m\) is called \emph{majorizing} in
\(\mathbb R^m\) if, for every \(\mathbf z\in\mathbb R^m\), there exists
\(\mathbf z'\in V\) such that $\mathbf z'\geq \mathbf z$ (\cite{aliprantis2007cones}).
For a vector sublattice with a nonnegative disjoint-support basis
\(\{\mathbf q_i\}_{i=1}^d\), \(V\) is majorizing if and only if the supports
of the basis vectors cover all coordinates, i.e.,  for every \(j\in\{1,\ldots,m\}\) there exists an \(i\)
such that
$\mathbf e_j^\top\mathbf q_i>0$. 
Indeed, if the supports cover all coordinates, then $\sum_{i=1}^d \mathbf q_i>0$ componentwise, and hence a sufficiently large multiple of this vector dominates any $\mathbf z\in\mathbb R^m$; conversely, if some coordinate is not covered, every vector in $V$ vanishes in that coordinate, so $V$ cannot be majorizing.
Figure \ref{fig:Sublattices} illustrates the notion of a linear subspace being a sublattice and a majorizing sublattice. 

\subsection{Solution of Max-Plus Linear Equations}
\label{Max_plus_sol}
We then present some well-known results for the max-plus linear equation \cite{butkovivc2010max}. 
\begin{equation}
    \mathbf{A}\boxplus \mathbf{x}=\mathbf{b} \label{MP_equation}.
\end{equation}
Its solution is usually computed in terms of the  maximum subsolution of
$\mathbf{A}\boxplus \mathbf{x} \leq \mathbf{b}$
given by
\[
\hat{\mathbf{x}}
=
\mathbf{A}^\star \boxplus' \mathbf{b},
\]
that is, $\hat{x}_i=
\min_j \{-A_{ji}+b_j\}.$
The equation has a solution if and only if
$\mathbf{A}\boxplus \hat{\mathbf{x}}=\mathbf{b}.$

Often the solution is non-unique. In that case, the complete solution
set admits a combinatorial description in terms of the coordinates of
the greatest subsolution that are attained with equality.

For each column \(j\), define its \textit{saturation set} as
\[
M_j
:=
\left\{
i\in\{1,\ldots,n\}:
A_{ij}+\hat{x}_j=b_i
\right\}.
\]
Thus, \(M_j\) contains the rows for which the \(j\)-th coordinate of
the greatest subsolution exactly attains the corresponding entry of
\(\mathbf b\).

Now consider any vector \(\mathbf x\leq\hat{\mathbf x}\), and define
\[
J(\mathbf x)
:=
\left\{
j\in\{1,\ldots,m\}:
x_j=\hat{x}_j
\right\}.
\]
The set \(J(\mathbf x)\) collects the coordinates that remain saturated
at their maximal admissible values.

A standard characterization of max-plus linear systems states that
$\mathbf A\boxplus\mathbf x=\mathbf b$
if and only if $
\mathbf x\leq\hat{\mathbf x}$
and the saturation sets corresponding to the saturated coordinates
cover all rows of the system, namely
\[
\bigcup_{j\in J(\mathbf x)} M_j
=
\{1,\ldots,n\}.
\]
Equivalently, every row \(i\) must be attained by at least one column
\(j\) for which \(x_j=\hat{x}_j\).

Let
\[
\mathcal C
:=
\left\{
J\subseteq\{1,\ldots,m\}:
\bigcup_{j\in J}M_j=\{1,\ldots,n\}
\right\}
\]
denote the family of covering sets. For each \(J\in\mathcal C\), define
\[
F_J
:=
\left\{
\mathbf x\in\mathbb R^m:
\mathbf x\leq\hat{\mathbf x},
\quad
x_j=\hat{x}_j,\ \ j\in J
\right\}.
\]
Then the complete solution set is given by
\[
\operatorname{SOL}(\mathbf A,\mathbf b)
=
\bigcup_{J\in\mathcal C} F_J.
\]
Each \(F_J\) is a face of the translated lower orthant $
\left\{
\mathbf x\in\mathbb R^m:
\mathbf x\leq\hat{\mathbf x}
\right\}.
$
Moreover, it is sufficient to retain only the inclusion-minimal
coverings, since every nonminimal covering generates a face contained
in the face associated with one of its minimal subcovers.

If $\mathbf{A}\boxplus \mathbf{\hat x}\neq\mathbf{b} $, then the vector $$ \mathbf {\bar x} = \hat{\mathbf x}+\gamma^\star\mathbf 1,$$ with $\gamma^\star=\frac{1}{2}\|\mathbf{A}\boxplus \mathbf{\hat x}-\mathbf{b}\|_\infty$, solves the $\ell_\infty$ approximation problem, that is
$$
\mathbf {\bar x}\in\arg\min_{\textbf x}\|\mathbf{A}\boxplus \mathbf{ x}-\mathbf{b} \|_\infty.
$$

\subsection{Tropical Polynomials}
\label{TRopPolyINtro}
A tropical polynomial in max-plus form is a convex piecewise-linear function \cite{maclagan2009introduction}
\[
p(\mathbf x)
=
\max_{j=1,\ldots,m}
\left\{
\mathbf a_j^\top \mathbf x+b_j
\right\}.
\]
Its Newton polytope is the convex hull of its slope vectors,
\[
\operatorname{Newt}(p)
=
\operatorname{conv}
\left\{
\mathbf a_1,\ldots,\mathbf a_m
\right\}.
\]
To retain the tropical coefficients \(b_j\), one considers the lifted points
$
(\mathbf a_j,b_j)\in\mathbb R^{d+1},
$
and defines the extended Newton polytope
\[
\operatorname{ENewt}(p)
=
\operatorname{conv}
\left\{
(\mathbf a_j,b_j):j=1,\ldots,m
\right\}.
\]
The tropical polynomial is completely determined by the upper hull of
\(\operatorname{ENewt}(p)\). In particular, an affine term is active on a
nonempty full-dimensional region if and only if its lifted point is an
upper-hull vertex. The normal cones of the upper faces are dual to the
linearity regions of \(p\). Moreover, ordinary addition of tropical polynomial functions corresponds
to Minkowski addition of their extended Newton polytopes
\cite{charisopoulos2018tropical}, \cite{KorMar2022}
\[
\operatorname{ENewt}(p_1+\cdots+p_n)
=
\operatorname{ENewt}(p_1)\oplus\cdots\oplus\operatorname{ENewt}(p_n),
\]
where the addition sign $\oplus$ on the right-hand side denotes the Minkowski sum.

For tropical polynomials \(p_1,\ldots,p_n\), consider the tropical map
$\mathbf F(\mathbf x)
=
\begin{bmatrix}
p_1(\mathbf x) & \cdots & p_n(\mathbf x)
\end{bmatrix}^{\top}$. \sloppy
Its linearity complex is the common refinement of the linearity complexes of its components. Equivalently, it coincides with the linearity complex of the scalar convex piecewise-linear function
$q(\mathbf x)=\sum_{i=1}^{n}p_i(\mathbf x).$
Consequently, the full-dimensional linearity regions of \(\mathbf F\) are in one-to-one correspondence with the upper-hull vertices of $\operatorname{ENewt}(q)
=
\operatorname{ENewt}(p_1)\oplus\cdots\oplus\operatorname{ENewt}(p_n);
$
see, e.g., \cite{montufar2022sharp}.

\section{Problem Formulations}
\label{sec:problems}

We consider the mixed tropical--linear model
\[
\mathbf y
\simeq
\mathbf A_T\boxplus(\mathbf A_L\mathbf x),
\]
where
$
\mathbf A_L\in\mathbb R^{m\times p},
~
\mathbf A_T\in\mathbb R_{\max}^{n\times m},
$
and each row and each column of $\mathbf A_T$ has at least one finite entry. 
Depending on which quantities are known and which are to be estimated,
this model gives rise to several related approximation problems.

\paragraph{Max-plus regression.}
Given \(\mathbf A_T\) and a target vector \(\mathbf y\), the max-plus
regression problem searches for
\[
\mathbf z^\star
\in
\arg\min_{\mathbf z}
\left\|
\mathbf y-\mathbf A_T\boxplus\mathbf z
\right\|.
\]
This corresponds to the special case \(\mathbf A_L=\mathbf I\).

\paragraph{Tropical Inversion Problem.}
Given \(\mathbf A_L\), \(\mathbf A_T\), and a target vector
\(\mathbf y\), the approximate Tropical Inversion Problem (TIP) is
\begin{equation}
\mathbf x^\star
\in
\arg\min_{\mathbf x\in\mathbb R^p}
\left\|
\mathbf y-
\mathbf A_T\boxplus(\mathbf A_L\mathbf x)
\right\|.\label{AppcxTIP}
\end{equation}
The exact TIP asks to find an $\mathbf{x}$, whenever one exists, such that
$\mathbf A_T\boxplus(\mathbf A_L\mathbf x)=\mathbf y.$

\paragraph{Tropical regression.}
Given input--output pairs
\[
(\mathbf x_k,\mathbf y_k),
\qquad
k=1,\ldots,N,
\]
the tropical regression problem estimates the matrices
\(\mathbf A_L\) and \(\mathbf A_T\) so that
\[
\mathbf y_k
\simeq
\mathbf A_T\boxplus(\mathbf A_L\mathbf x_k),
\qquad
k=1,\ldots,N.
\]
For example, one may consider
\[
\min_{\mathbf A_L,\mathbf A_T}
\sum_{k=1}^{N}
\left\|
\mathbf y_k-
\mathbf A_T\boxplus(\mathbf A_L\mathbf x_k)
\right\|^2.
\]

\paragraph{Tropical compression.}
Given only observations
$
\mathbf y_1,\ldots,\mathbf y_N,
$
the tropical compression problem jointly estimates
\(\mathbf A_L\), \(\mathbf A_T\), and latent vectors
\(\mathbf x_1,\ldots,\mathbf x_N\) such that
\[
\mathbf y_k
\simeq
\mathbf A_T\boxplus(\mathbf A_L\mathbf x_k).
\]
A typical formulation is
\[
\min_{\mathbf A_L,\mathbf A_T,\{\mathbf x_k\}}
\sum_{k=1}^{N}
\left\|
\mathbf y_k-
\mathbf A_T\boxplus(\mathbf A_L\mathbf x_k)
\right\|^2.
\]

Among these problems, TIP plays a central role in the present work.
In particular, several of the remaining approximation problems can be
reformulated or reduced to instances of tropical inversion.

\begin{figure} 
    \centering
    \includegraphics[width=0.6\textwidth]{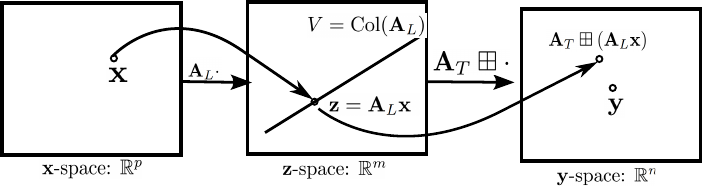}
    \caption{The tropical mapping. The input space we also call the $\mathbf x$-space is $\mathbb R^p$, the intermediate space $\mathbb R^m$ is also called the $\mathbf z$-space and the output space $\mathbb R^n$ is also called the  $\mathbf y$-space. }
    \label{fig:SPaces}
\end{figure}

\subsection{Motivating Examples and Relationship With Other Problems }
\subsubsection{Bellman Equations as Tropical Inversion}
\label{sec:bellman-tip}

We first consider the Bellman equation associated with a finite
discounted Markov decision process. Let the state and action spaces be
\[
\mathcal S=\{1,\ldots,m_s\}, \qquad \mathcal A=\{1,\ldots,m_a\},
\]
and \(r(s,a)\) denote the immediate reward obtained by taking
action \(a\) at state \(s\).  The optimal value function
$\mathbf V
=
[V_1,\ldots,V_{m_s}]^\top
$
satisfies the well-known Bellman equation
\begin{equation}
V_s
=
\max_{a\in\mathcal A}
\left\{
r(s,a)
+
\gamma \mathbf p_{s,a}^\top \mathbf V
\right\},
\qquad
s=1,\ldots,m_s.
\label{eq:bellman}
\end{equation}
where $\mathbf p_{s,a}
=
\bigl[
p_{s,a}(1),\ldots,p_{s,a}(m_s)
\bigr]^\top
$ is the corresponding transition-probability vector and
\(\gamma\in(0,1)\) is the discount factor.

Subtracting \(V_s\) from both sides gives
\begin{equation}
0
=
\max_{a\in\mathcal A}
\left\{
r(s,a)
+
\tilde{\mathbf p}_{s,a}^{\top}\mathbf V
\right\},
\qquad
s=1,\ldots,m_s,
\label{eq:bellman-zero}
\end{equation}
where
$
\tilde{\mathbf p}_{s,a}
:=
\gamma\mathbf p_{s,a}-\mathbf e_s,
$
and \(\mathbf e_s\) denotes the \(s\)-th canonical basis vector.

This establishes Bellman's equation as a structured instance of TIP.
In this case, the unknown input is the value vector \(\mathbf V\), the
ordinary linear map is determined by the transition probabilities and
the discount factor, and the max-plus map encodes the maximization over
actions together with the rewards.

\begin{example}
In this example there are two states $s\in\{1,2\}$, and two actions $a\in\{1,2\}$. The transition probability matrices \(P_a(s,s')\) under actions $1$ and $2$ are
\begin{equation}
\mathbf P_1 = \begin{bmatrix}0.9&0.1\\0.4&0.6\end{bmatrix},\qquad\mathbf P_2 = \begin{bmatrix}0.2&0.8\\0.1&0.9\end{bmatrix}.\nonumber
\end{equation}
Denoting the values of the reward $r(s,a)$ as $r_{s,a}$, the Bellman equation becomes
\begin{align*}
V_1 &= \max ( r_{1,1}+\gamma(0.9V_1+0.1V_2),r_{1,2}+\gamma(0.2V_1+0.8V_2)),\\
V_2 &= \max ( r_{2,1}+\gamma(0.4V_1+0.6V_2),r_{2,2}+\gamma(0.1V_1+0.9V_2)).
\end{align*}
Equivalently, subtracting $V_s$ from both sides
\begin{align*}
0 &= \max ( r_{1,1}+[0.9\gamma -1 ~~0.1\gamma]\mathbf V ,~r_{1,2}+[0.2\gamma-1~~0.8\gamma]\mathbf V)\\
0 &= \max ( r_{2,1}+[0.4\gamma  ~~0.6\gamma-1]\mathbf V,~r_{2,2}+[0.1\gamma  ~~0.9\gamma-1]\mathbf V)
\end{align*}
Then, Bellman equation can be written as 
$\mathbf 0=\mathbf A_T\boxplus (\mathbf A_L \mathbf V),$
with
 $$~~~~~~~~~~~~~~~~~~\mathbf A_L =
\begin{bmatrix}
0.9\gamma-1 & 0.2\gamma-1 & 0.4\gamma & 0.1\gamma\\
0.1\gamma   & 0.8\gamma   & 0.6\gamma-1 & 0.9\gamma-1
\end{bmatrix}^{T}
,\qquad \mathbf A_T = \begin{bmatrix} r_{1,1}&r_{1,2}&-\infty&-\infty\\-\infty&-\infty&r_{2,1}&r_{2,2}\end{bmatrix}.\hfill ~~~~~~~~~~~~~~~~~~\vartriangle$$
\end{example}

\subsubsection{The Tropical Regression and Convex Piecewise-Linear Fitting}
\label{sec:tropical-regression}

Tropical regression problem, and particularly its variant with scalar targets, has been studied in depth in the literature. 
The relation with TIP becomes apparent when the training samples are stacked into a single system. Let
\[
\boldsymbol\theta
=
\operatorname{vec}
\left(
\{\mathbf a_j,b_j\}_{j=1}^{m}
\right)
\]
collect the unknown parameters of the affine pieces. Evaluating all
\(m\) affine functions at all \(N\) samples is an ordinary linear
operation in \(\boldsymbol\theta\). Hence, for appropriate matrices
\(\tilde{\mathbf A}_L\) and
\(\tilde{\mathbf A}_T\) (see Appendix \ref{app:pwl-tip}),
tropical regression can be written as
\begin{equation}
\min_{\boldsymbol\theta}
\left\|
\mathbf y-
\tilde{\mathbf A}_T
\boxplus
\left(
\tilde{\mathbf A}_L\boldsymbol\theta
\right)
\right\|_2^2,
\label{eq:pwl-tip}
\end{equation}
where
$\mathbf y=[y_1,\ldots,y_N]^\top.$

The preceding reduction has an immediate complexity implication. Global fitting of a convex piecewise-affine function with a prescribed number of affine pieces is NP-hard (\cite{ghosh2021max}), as shown through a reduction from phase retrieval, which is itself NP-hard (\cite{fickus2014phase}). Since every such fitting problem can be transformed in polynomial time into a TIP of the form \eqref{eq:pwl-tip}, we obtain the following result.

\begin{corollary}
The general Tropical Inversion Problem under the $2$-norm is NP-hard.
\end{corollary}
\begin{proof}
Convex piecewise-linear fitting is NP-hard. The construction above
maps an instance of convex piecewise-linear fitting to an instance of
TIP using matrices of polynomial size. Hence convex piecewise-linear
fitting polynomially reduces to TIP.
\end{proof}

\begin{remark}
\cite{buchinskiy2024complexity} show that a version of the exact TIP is NP-hard. In particular, they consider equations of the form $$\max_{i,j}\{x_i^1+x^2_j+a_{ij}\}=0,$$
    which correspond to intermediate space variables $z_{ij}=x^1_i+x^2_j.$
\end{remark}

\subsubsection{Tropical Matrix Factorization}
\label{sec:tmf-tip}

We next consider Tropical Matrix Factorization (TMF). Given a matrix
$
\mathbf B\in\mathbb R^{n\times p},
$ and a prescribed tropical rank parameter $r<\min\{n,p\},$
the tropical low-rank approximation problem seeks matrices
$
\mathbf C\in\mathbb R^{n\times r},
~
\mathbf D\in\mathbb R^{r\times p},
$
such that their max-plus product approximates \(\mathbf B\). For the
Frobenius norm, the problem is
\begin{equation}
\min_{\mathbf C,\mathbf D}
\left\|
\mathbf B-\mathbf C\boxplus\mathbf D
\right\|_F^2.
\label{eq:tmf}
\end{equation}
Componentwise,
\begin{equation}
[\mathbf C\boxplus\mathbf D]_{ij}
=
\max_{k=1,\ldots,r}
\left\{
C_{ik}+D_{kj}
\right\}.
\label{eq:tmf-entry}
\end{equation}

The TMF problem can be represented as a Tropical Inversion Problem.
To see this, collect the entries of the two unknown factors into a
single vector
\begin{equation}
\mathbf x
=
\begin{bmatrix}
\operatorname{vec}(\mathbf C)\\
\operatorname{vec}(\mathbf D)
\end{bmatrix},
\label{eq:tmf-x}
\end{equation}
and define
$
\mathbf y:=\operatorname{vec}(\mathbf B).
$
For every triple \((i,j,k)\), the quantity
$C_{ik}+D_{kj}$
is an ordinary linear function of \(\mathbf x\). Hence there exists an
ordinary matrix \(\mathbf A_L\) such that
$\mathbf A_L\mathbf x
$
contains all quantities \(C_{ik}+D_{kj}\).
A max-plus matrix \(\mathbf A_T\) can then be constructed so that, for
each pair \((i,j)\), it selects the \(r\) quantities
\[
C_{i1}+D_{1j},\ldots,C_{ir}+D_{rj}
\]
and takes their maximum. Consequently,
\begin{equation}
\mathbf A_T\boxplus(\mathbf A_L\mathbf x)
=
\operatorname{vec}
\left(
\mathbf C\boxplus\mathbf D
\right).
\label{eq:tmf-tip-map}
\end{equation}
The explicit construction of \(\mathbf A_L\) and \(\mathbf A_T\) is
given in Appendix~\ref{app:tmf-tip}.

Problem~\eqref{eq:tmf} becomes
\begin{equation}
\min_{\mathbf x}
\left\|
\mathbf y-
\mathbf A_T\boxplus(\mathbf A_L\mathbf x)
\right\|_2^2.
\label{eq:tmf-as-tip}
\end{equation}
Thus, tropical low-rank matrix approximation is a structured instance
of the Tropical Inversion Problem.

\begin{remark}
\cite{shitov2014complexity} shows that the exact tropical low-rank approximation is NP-hard. Since the construction
above is polynomial in the dimensions of the factorization problem,
TMF provides an alternative polynomial reduction establishing the
NP-hardness of the general exact TIP.
\end{remark}

\subsubsection{Tropical Compression}
\label{sec:tropical-compression}
Tropical compression can be viewed as a latent-variable extension
of tropical regression, where the inputs are not observed and must also
be estimated. Equivalently, if
\[
\mathbf Y=
\begin{bmatrix}
\mathbf y_1 & \cdots & \mathbf y_N
\end{bmatrix},
\]
the problem seeks a structured low-dimensional representation of the
columns of \(\mathbf Y\) through the mixed tropical--linear map.

The formulation interpolates between familiar matrix-factorization
models. In particular, appropriate special choices of
\(\mathbf A_T\) or \(\mathbf A_L\) recover ordinary low-rank
factorization and tropical low-rank factorization, respectively.
Hence tropical compression provides a common framework for linear and
tropical latent-factor representations.

\begin{remark}
Tropical compression can equivalently be viewed as a Tropical Matrix
Factorization problem with an additional ordinary low-rank constraint.
Indeed, defining
\[
\mathbf X
=
\begin{bmatrix}
\mathbf x_1 & \cdots & \mathbf x_N
\end{bmatrix},
\qquad
\mathbf C:=\mathbf A_L\mathbf X,
\]
we have
$\operatorname{rank}(\mathbf C)\leq p. $
Tropical compression  is equivalently written as
\begin{equation}
\min_{\mathbf A_T,\mathbf C}
\left\|
\mathbf Y-\mathbf A_T\boxplus\mathbf C
\right\|_F^2
\qquad
\text{subject to }
\operatorname{rank}(\mathbf C)\leq p.
\label{eq:tc-constrained-tmf}
\end{equation}
Conversely, any feasible matrix \(\mathbf C\) satisfying
\(\operatorname{rank}(\mathbf C)\leq p\) admits an ordinary rank
factorization
\[
\mathbf C=\mathbf A_L\mathbf X,
\]
possibly after padding the factors with zero rows or columns.
\end{remark}

\section{Conditions for Exact and Approximate Tropical Inversion}

In this section, we study exact solvability of the Tropical Inversion Problem, and give some upper bounds for the approximate TIP. We first derive necessary conditions that can be checked efficiently, and then identify tractable subclasses admitting stronger solvability characterizations.

For easy reference, Figure \ref{fig:SPaces} shows the input, intermediate and output spaces, where the conditions will be expressed.

\subsection{Necessary Conditions }

The following proposition gives two simple necessary conditions for exact solvability. The first condition concerns the $\mathbf z$-space and the second the input space. 

\begin{proposition}
\label{NecessaryCondProposition}
Suppose that the exact Tropical Inversion Problem
\[
\mathbf{y}
=
\mathbf{A}_T\boxplus(\mathbf{A}_L\mathbf{x})
\]
admits a solution. Then the following necessary conditions hold:
\begin{itemize}
    \item[(i)] The corresponding max-plus equation $\mathbf{A}_T\boxplus\mathbf{z}=\mathbf{y}$ has a solution.
    \item[(ii)] The system of ordinary linear inequalities
    \[
    \mathbf{A}_L\mathbf{x}
    \leq
    \mathbf{b},
    \qquad
    \mathbf{b}
    :=
    \mathbf{A}_T^\star\boxplus' \mathbf{y},
    \]
    is feasible.
\end{itemize}
\end{proposition}

\begin{proof}
From the assumption, the max-plus equation \begin{equation}
\mathbf{A}_T\boxplus\mathbf z=\mathbf{y}, \label{MP_eq}
\end{equation}
has a solution  $\mathbf{z}:=\mathbf{A}_L\mathbf{x}$. 
Therefore, the maximum sub-solution of \eqref{MP_eq} is also a solution, i.e., (i) holds true. 

For the second condition, by residuation,
\[
\mathbf{A}_T\boxplus\mathbf{z}\leq\mathbf{y}
\quad\Longleftrightarrow\quad
\mathbf{z}
\leq
\mathbf{A}_T^\star\boxplus'\mathbf{y}.
\]
Since \(\mathbf{z}=\mathbf{A}_L\mathbf{x}\), every exact solution satisfies
\[
\mathbf{A}_L\mathbf{x}
\leq
\mathbf{A}_T^\star\boxplus'\mathbf{y}.
\]
Hence the corresponding system of linear inequalities is feasible.
\end{proof}
\subsection{Geometric Conditions in the Input Space}

We next turn to a geometric view of exact tropical inversion in the
$\mathbf x$-space. Assume that the necessary conditions of
Proposition~\ref{NecessaryCondProposition} are satisfied. For each
output coordinate \(i=1,\ldots,n\), define
\[
f_i(\mathbf x)
:=
\mathbf A_{T,i}\boxplus(\mathbf A_L\mathbf x)
=
\max_{j=1,\ldots,m}
\left\{
A_{T,ij}+[\mathbf A_L\mathbf x]_j
\right\}.
\]
The corresponding sublevel set is
\begin{equation}
S_i
:=
\left\{
\mathbf x\in\mathbb R^p:
f_i(\mathbf x)\leq y_i
\right\}.
\label{eq:input_sublevel_set}
\end{equation}
Since \(f_i\) is the maximum of finitely many affine functions,
\(S_i\) is a convex polyhedron. More explicitly,
$
S_i
=
\bigcap_{j=1}^{m}
\left\{
\mathbf x\in\mathbb R^p:
A_{T,ij}+[\mathbf A_L\mathbf x]_j\leq y_i
\right\}.
$

We assume throughout this subsection that the level \(y_i\) does not
contain a full-dimensional plateau of \(f_i\), so that
\begin{equation}
\left\{
\mathbf x:f_i(\mathbf x)=y_i
\right\}
=
\partial S_i,
\label{eq:level_boundary}
\end{equation}
and thus, each scalar equation
$
\mathbf A_{T,i}\boxplus(\mathbf A_L\mathbf x)=y_i
$
corresponds geometrically to the boundary of the convex polyhedron
\(S_i\). The exact Tropical Inversion Problem is, thus,
equivalent to (for an illustration see Figure \ref{fig:2DistinctSLNS})
\begin{equation}
\bigcap_{i=1}^{n}\partial S_i\neq\emptyset.
\label{eq:boundary_intersection}
\end{equation}
Notice also that
 the feasibility condition in
Proposition~\ref{NecessaryCondProposition} guarantees that the
polyhedra \(S_i\) have a nonempty common intersection. Exact
solvability requires the stronger condition that their boundaries have a common point. 

For two outputs, the latter condition admits a particularly simple
geometric sufficient condition.

\begin{proposition}[A two-output sufficient condition]
\label{prop:two-output-condition}
Assume that \(n=2\), \(p\geq2\), and that the conditions of
Proposition~\ref{NecessaryCondProposition} hold. Suppose further that
\(S_1\) and \(S_2\) are full-dimensional convex polyhedra satisfying
\eqref{eq:level_boundary}, that at least one of them is bounded, and
that neither one contains the other.
Then
$
\partial S_1\cap\partial S_2\neq\emptyset
$, and  the exact Tropical Inversion Problem admits a solution.
\end{proposition}

\begin{proof}
By Proposition~1, we have $S_1 \cap S_2 \neq \emptyset$.
Without loss of generality, assume that $S_1$ is bounded. Suppose, for contradiction, that
\[
\partial S_1 \cap \partial S_2 = \emptyset.
\]

Since $p \ge 2$ and $S_1$ is full-dimensional and convex, its boundary
$\partial S_1$ is connected. By connectedness,  $\partial S_1$ should lie entirely either in
$\operatorname{int}(S_2)$ or in $\mathbb{R}^p \setminus S_2$. 

In the first case, since $S_1$ is a compact convex set,
\[
S_1 = \operatorname{conv}(\partial S_1),
\]
and therefore, by convexity of $S_2$, $S_1 \subset S_2$, which contradicts the assumption that neither set contains the other.

In the second case, since $S_1 \cap S_2 \neq \emptyset$, choose
$x \in S_1 \cap S_2$. Since $S_2$ does not intersect $\partial S_1$, we must
have $x \in \operatorname{int}(S_1)$. Moreover, because $S_2 \not\subset S_1$,
there exists $y \in S_2 \setminus S_1$. By convexity of $S_2$, the segment
$[x,y]$ is contained in $S_2$. Since $x \in \operatorname{int}(S_1)$ and
$y \notin S_1$, the segment $[x,y]$ must intersect $\partial S_1$, which
contradicts
$\partial S_1 \subset \mathbb{R}^p \setminus S_2$. Thus, $\partial S_1 \cap \partial S_2 \not= \emptyset$ and TIP has a solution.
\end{proof}

\begin{remark}
The conditions of Proposition \ref{prop:two-output-condition} are easy to check using linear programming. 
\end{remark}

\begin{example}
\label{Ex:2shapes}
Consider the matrices $$\mathbf A_L = \left [\begin{matrix}-1&0\\0&-1\\1&1\\-1&1 \end{matrix}\right], ~~\mathbf A_T = \left [\begin{matrix}0&0&-1&-\infty\\  -0.5&-\infty     &-\infty & 0\end{matrix}\right]$$
and the target vector $\mathbf{y}=\left [\begin{matrix}0&0.3 \end{matrix}\right]^T.$
Then, the sets become:
\begin{align*}
    S_1 &= \{(x_1,x_2)\in\mathbb R^2:x_1\geq 0,x_2\geq 0,x_1+x_2\leq1\}\\
    S_2 &= \{(x_1,x_2)\in\mathbb R^2:x_1\geq -0.8,x_1- x_2\geq -0.3\}  
\end{align*}
$S_1$ is a (bounded) triangle, and $S_2$ is an unbounded angular sector. The sets intersect but $S_1\not\subset S_2$. The two solutions are: 
$$\mathbf x^{(1)}=\left[\begin{matrix}
    0\\0.3
\end{matrix}\right],~~\mathbf x^{(2)}=\left[\begin{matrix}
    0.35\\0.65
\end{matrix}\right]. $$
The solution set is shown in Figure  \ref{fig:2DistinctSLNS}. \hfill $\vartriangle$
\begin{figure} 
    \centering
    \includegraphics[width=0.15\textwidth]{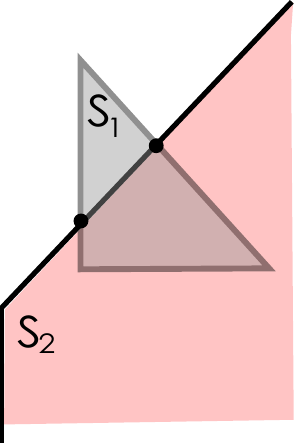}
    \caption{Geometry of Example~\ref{Ex:2shapes}.
The exact TIP solutions are the intersection points
\(\partial S_1\cap\partial S_2\), marked by black dots.
Here \(S_1\) is bounded, \(S_2\) is unbounded, and neither set
contains the other. }
    \label{fig:2DistinctSLNS}
\end{figure}

\end{example}

\subsection{Combinatorial Structure in the Intermediate Space}
\label{sec:solution_structure}
We next describe sufficient conditions in the intermediate $\mathbf z$-space.
We can view the solution set of the exact TIP as the intersection of the solutions of the corresponding max-plus equation $\mathbf A_T \boxplus\mathbf z = \mathbf{y}$ and $V = \operatorname{Col}(\mathbf{A}_L)$. 
That is, the feasible intermediate-space solution set is
\begin{equation}
    \operatorname{SOL}_{V}(\mathbf{A}_T,\mathbf{y})
    =
    V\cap\operatorname{SOL}(\mathbf{A}_T,\mathbf{y})
    =
    \bigcup_{J\in\mathcal{C}}
    \left(V\cap\mathcal{F}_J\right).
    \label{eq:mixed_solution_union}
\end{equation}

Equivalently, in terms of the original variable \(\mathbf{x}\), each
covering \(J\in\mathcal{C}\) gives rise to the ordinary polyhedral feasibility problem
\begin{equation}
\begin{aligned}
    \mathbf{A}_L\mathbf{x} &\leq \mathbf{b},\qquad
    [\mathbf{A}_L\mathbf{x}]_j &= b_j,
        ~~ j\in J.
\end{aligned}
\label{eq:cover_polyhedron_x}
\end{equation}
Thus, the exact TIP is solvable if and only if at least one of the
polyhedra in \eqref{eq:cover_polyhedron_x}, indexed by a covering
\(J\), is nonempty.

This representation separates two sources of difficulty in the exact
TIP. The max-plus equation determines a combinatorial family of
coverings, whereas the ordinary linear map determines which of the
corresponding polyhedral faces intersect the linear subspace
\(\operatorname{Col}(\mathbf{A}_L)\).

\subsubsection{Probabilistic Sufficient Conditions for random $V$ }

Then we examine the situation in the intermediate $z$-space and ask what linear subspaces $V$ intersect the faces $F_j$ of the max-plus solution set. It turns out that, if we choose the subspace $V$ uniformly at random,  this happens with large probability for some combinations of the dimensions $p,m,n$. To motivate the analysis, we first give an example. 

\begin{figure} 
    \centering    \includegraphics[width=0.7\textwidth]{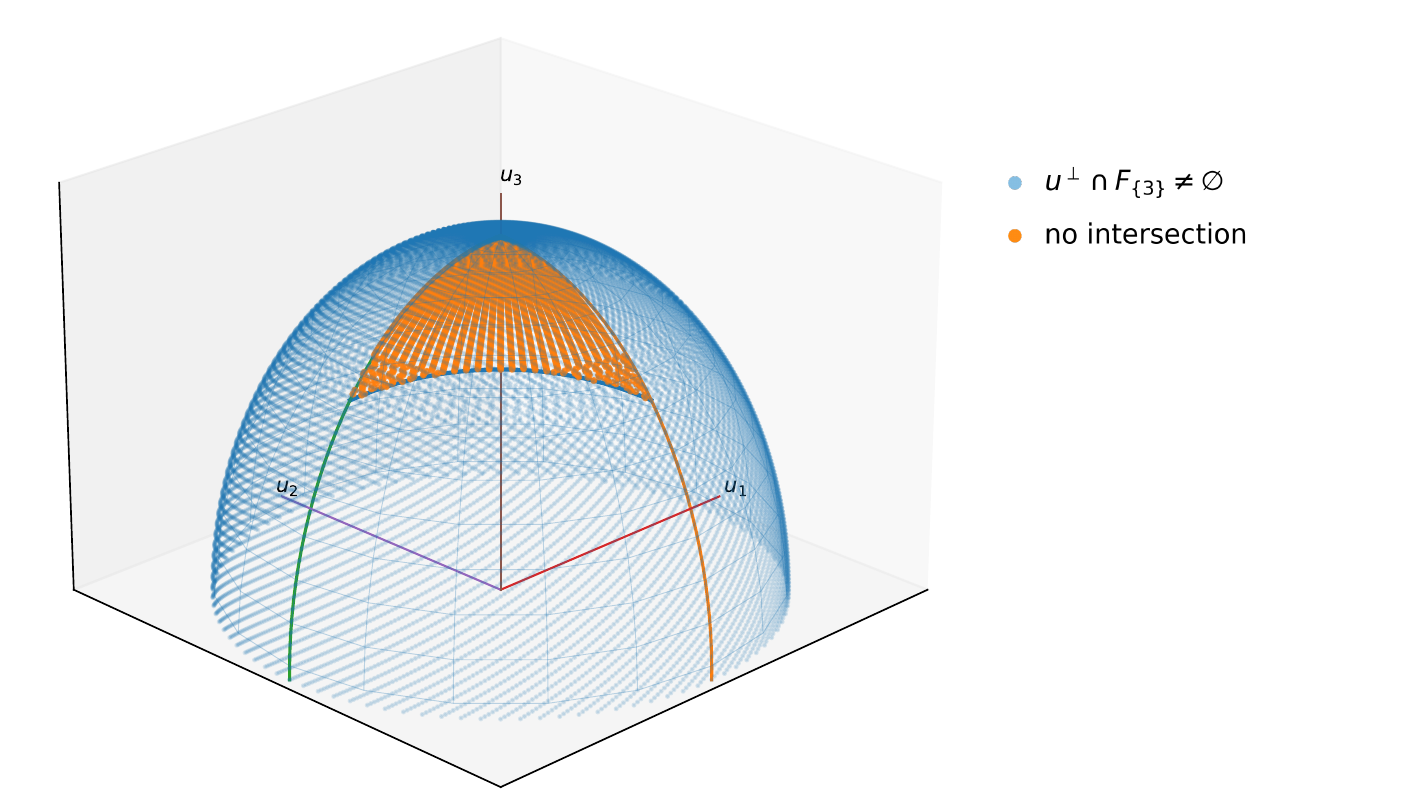}
    \caption{The set of unit normal vectors $\mathbf u$ that the corresponding linear subspace $V=\mathbf u^\perp$ intersect $F_{\{3\}}$ in Example \ref{Ex_sphere}. The blue points correspond to unit normals $\mathbf u$, such that t $V=\mathbf u^\perp$ intersects the max-plus solution set, whereas the orange ones to normal directions, for which there is no intersection.}
    \label{Half_Sphere}
\end{figure}

\begin{example}
\label{Ex_sphere}
    In this example, $$\mathbf A_T = \left[ \begin{matrix}
        0&0&0\\1&-1&2
    \end{matrix}\right],~~~\mathbf y =  \left[ \begin{matrix}
   3\\5
    \end{matrix}\right].$$
    The set of solutions is described by the single minimal covering $J=\{3\}$, and the corresponding face is $F_{\{3\}}=\{(z_1,z_2,z_3)\in\mathbb
    R^3:z_1\leq 3,z_2\leq 3,z_3=3\}$.

Now let \(V\subset\mathbb R^3\) be a two-dimensional random subspace. Such a subspace is characterized by its unit normal direction. If $V=\operatorname{Col}(\mathbf A_L)$, where $\mathbf A_L\in\mathbb R^{3\times 2}$ has i.i.d. standard Gaussian entries, then $V$ is uniformly distributed on the Grassmannian $\mathrm{Gr}(2,3)$, and its unit normal direction $\mathbf u$ is uniformly distributed on the sphere, up to the identification $\mathbf u\sim-\mathbf u$.
 Figure \ref{Half_Sphere} shows the normal directions $\mathbf u $ for which the corresponding subspace $V=\mathbf u^\perp$ intersects the face $F_{\{3\}}$, with blue color and directions where there is no intersection with orange. \hfill $\vartriangle$
\end{example}

 Next, we study the probability that TIP admits a solution when
$V$ is chosen uniformly at random from the Grassmannian $\mathrm{Gr}(d,m)$. Here, uniformity refers to the unique orthogonally invariant probability measure on $\mathrm{Gr}(d,m)$ 
\cite[Section~5.2.6]{vershynin2018high}.
For example, this distribution arises when $V=\operatorname{Col}(A_L)$ and $A_L\in\mathbb{R}^{m\times d}$ has i.i.d.\ standard Gaussian entries. The following proposition uses Wendel's theorem (\cite{wendel1962problem}) to derive a lower bound on this probability.

\begin{proposition}[A probabilistic sufficient condition]
\label{prop:probabilistic-sufficient}
Fix matrix $\mathbf A_T$ and vector $\mathbf y$ and assume that (i) of Proposition \ref{NecessaryCondProposition} is satisfied. Let $
\hat{\mathbf z}
=
\mathbf A_T^\star\boxplus'\mathbf y$, be the principal solution and \(J\subseteq\{1,\ldots,m\}\) be a
covering set, so that
\[
F_J
:=
\left\{
\mathbf z\in\mathbb R^m:
z_j=\hat z_j,\ j\in J,
\quad
z_i\leq\hat z_i,\ i\notin J
\right\}
\]
is contained in
\(\operatorname{SOL}(\mathbf A_T,\mathbf y)\), that is, the dimension of $F_J$ is $q:=m-|J|$.

Let $V$ be a uniformly random element of $\mathrm{Gr}(d,m)$,
and assume that $q+d>m$.
Then
\[
\mathbb P\!\left(V\cap F_J\neq\varnothing\right)
\geq
1-
2^{-(q-1)}
\sum_{\ell=0}^{r-1}
\binom{q-1}{\ell},
\]
where $r:=m-d$ is the codimension of $V$. Consequently, if \(V=\operatorname{Col}(\mathbf A_L)\), the same
quantity is a lower bound on the probability that the exact Tropical
Inversion Problem
$
\mathbf A_T\boxplus(\mathbf A_L\mathbf x)=\mathbf y
$
is solvable.
\end{proposition}
\begin{proof}
    The proof is given in Appendix \ref{AP:Wendel}.
\end{proof}
Observe that, whenever the max-plus equation $\mathbf A_T\boxplus\mathbf z=\mathbf y$ is solvable, there exists an inclusion-minimal covering $J$, with $|J|\le n$, and hence $ q:=\dim F_J=m-|J|\ge m-n$.
This yields the following corollary.

\begin{corollary}
\label{SolutionBounds}
Suppose that the max-plus equation
$
\mathbf A_T\boxplus\mathbf z=\mathbf y
$
has a solution, and let
$V=\operatorname{Col}(\mathbf A_L)$ be a uniformly distributed random
$p$-dimensional subspace of $\mathbb R^m$. If $n<p<m$, then the exact TIP
has a solution with probability at least
\[
1-
2^{-(m-n-1)}
\sum_{\ell=0}^{m-p-1}
\binom{m-n-1}{\ell}.
\]
If, in addition,
$2p> m+n-1,$
then, using Hoeffding's inequality for the symmetric binomial
distribution, the solution probability is at least
\[
1-
\exp\left(
-\frac{(2p-m-n+1)^2}
{2(m-n-1)}
\right).
\]
\end{corollary}

For the case of $V$ of  codimension $1$, there is an interesting fact: 
$$\operatorname{ conv}(\cup_{i} F_{J_i})\cap V\neq\emptyset\iff \exists i: F_{J_i}\cap V\neq\emptyset$$
Its proof is elementary but, for completeness, is given in Appendix \ref{lem:hyperplane-convex-hull}.
Furthermore, the set $\operatorname{ conv}(\cup_{i} F_{J_i})=\operatorname{ conv}(\text{SOL}(\mathbf A_T,\mathbf y))$ is easy to compute. 

The following corollary follows directly from this fact. 
\begin{corollary}
    Let $V$ have dimension $d=m-1$, suppose that $ \mathbf 0\in\operatorname{ conv}(\text{SOL}(\mathbf A_T,\mathbf y))$. Then, the TIP has a solution.
\end{corollary}

The next corollary uses the fact above and Proposition \ref{prop:probabilistic-sufficient}.
\begin{corollary}
    Let $V$ be of dimension $d=m-1$, and the convex hull of the solution set have dimension $ q=\operatorname{dim}(\operatorname{ conv}(\text{SOL}(\mathbf A_T,\mathbf y)))$. If $q>1$, and $V$ is a uniformly random element of $\mathrm{Gr}(d,m)$, the TIP has a solution with probability at least $$1-2^{-(q-1)}.$$
\end{corollary}

\subsubsection{Connections with Region-Counting Results}

The approximate TIP  \eqref{AppcxTIP} is a non-convex optimization problem. However, the tropical map $\mathbf F(\mathbf x)=\mathbf A_T\boxplus (\mathbf A_L\mathbf x)$ is piecewise-affine. Restricting the TIP to a single linearity region reduces the exact
problem to a linear feasibility problem, and the corresponding
norm-based approximation problem to a convex optimization problem. The regions of linearity could be described naturally in the intermediate $\mathbf z$-space. 

To identify the linear regions of $\mathbf F$, we can utilize a two-step procedure. First, find the linear regions of $\mathbf G(\mathbf z)=A_T\boxplus \mathbf z$, and then examine which of these regions intersect $V=\operatorname{Col}(\mathbf A_L)$. 
The problem of determining the linear regions of a max-plus map is extensively studied in the literature \cite{develin2004tropical,joswig2021essentials}. The number of linear regions of $\mathbf G$ is at most
$${\mathcal N}_1=\binom{n+m-1}{n}.$$

\begin{figure} 
    \centering
    \includegraphics[width=1\textwidth]{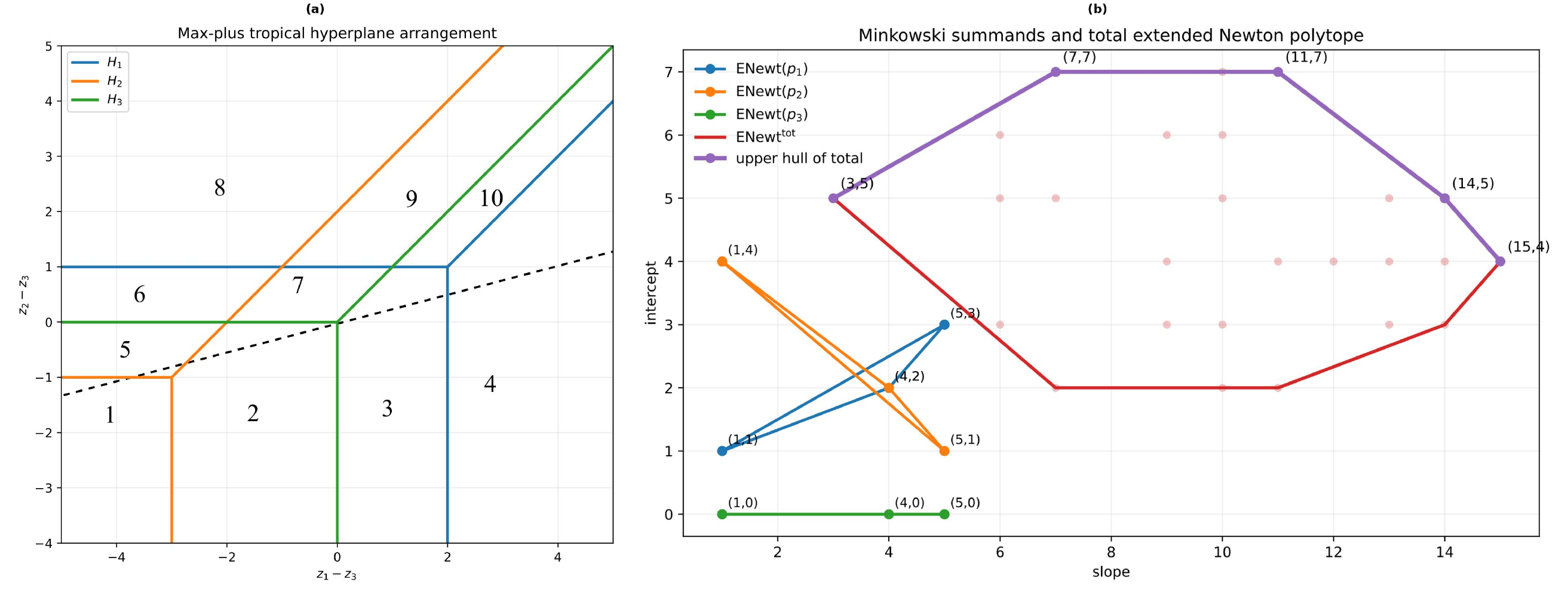}
    \caption{a) Tropical Hyperplane arrangement of Example \ref{ex:NumbofReg} and its intersection with $V$. It represents the intersection of the linearity regions of the map $\mathbf z\mapsto \mathbf A_T\boxplus \mathbf z $ with the plane $z_3=0$. Equivalently it represents the linearity regions in $(w_1,w_2)=(z_1-z_3,z_2-z_3)$ coordinates. The linear subspace $\mathbf z=x[1~4~5]^T$ in $(w_1,w_2)$ coordinates becomes $w_1=4w_2$.\newline
b) The extended Newton polytopes}
    \label{fig:TropHyperplaneArangements}
\end{figure}

Geometrically, the linear regions of a max-plus map $\mathbf G$ correspond to the full-dimensional cells of a tropical hyperplane arrangement.  
\begin{example}
\label{ex:NumbofReg}
    Consider the matrix $$\mathbf A_T=\begin{bmatrix}
        1&2&3\\4&2&1\\0&0&0
    \end{bmatrix}.$$
    There is a convenient way to represent the linear parts of $\mathbf F(\mathbf x)=\mathbf A_T\boxplus (\mathbf A_L\mathbf x)$ when $\mathbf z$ is of dimension 3. Observing that adding the same constant to all the coordinates does not change the maximizing terms, and thus the linear regions, we can present the situation on the plane $(z_1-z_3,z_2-z_3)$ which also presents the intersection with the horizontal plane $z_3=0$. Now consider $A_L=\begin{bmatrix}
        1&4&5
    \end{bmatrix}^T$. Then, in the corresponding $(w_1,w_2)=(z_1-z_3,z_2-z_3)$ coordinates, the line projects to $w_1=4w_2$. Figure \ref{fig:TropHyperplaneArangements} shows the different regions in the $\mathbf w$-plane, as well as the five regions intersected by $V$. Observe that different lines intersect different numbers of linear regions. \hfill $\vartriangle$
\end{example}

An alternative is to identify the linearity regions directly in the input $\mathbf{x}$-space. As discussed in 
\ref{TRopPolyINtro}, the linear regions of $\mathbf F$ are in one-to-one correspondence with the vertices of the upper hull of the  extended Newton polytope: 
\begin{equation}
\operatorname{ENewt}^{\text{tot}}=\operatorname{ENewt}(p_1)\oplus\cdots\oplus\operatorname{ENewt}(p_n),
\label{MinkSum}    
\end{equation}
where $p_i(\mathbf x)= [\mathbf A_T]_i\boxplus\mathbf (\mathbf A_L\mathbf x)=\bigvee_j( [ \mathbf A_L]_j\mathbf x+[ A_T]_{ij})$, and $[\mathbf A_L]_j$ is the $j$-th row of $\mathbf A_L$. Observe that all $p_i$'s have the same set of slopes $[\mathbf A_L]_j$, $j=1,\dots,m$. The extended Newton polytopes for the polynomials in the Example \ref{ex:NumbofReg}  are shown in Figure \ref{fig:TropHyperplaneArangements}(b).

We use the results in \cite{montufar2022sharp} that give the number of linear regions in maxout neural networks. They provide the following bound 
$$\mathcal N_2= \sum_{j=0}^{\min\{n,p\}}\binom{n}{j}(m-1)^j$$
for the number of points in the upper hull of the Minkowski sum in  \eqref{MinkSum}. 
However, they do not assume that the  tropical polynomials have the same slope coefficients. So, this bound is not necessarily sharp in our case.

Combining the above, we have the following proposition. 

\begin{proposition}
\label{Prop:number_of_regions}
    The number of linear regions of $\mathbf{F}$ is at most 
    $$\min(\mathcal{N}_1,\mathcal{N}_2)=\min\left( \binom{n+m-1}{n}, \sum_{j=0}^{\min\{n,p\}}\binom{n}{j}(m-1)^j\right )$$
\end{proposition}
\begin{remark}
When $p$ is large, for example $p\simeq m$, bound $\mathcal N _1$ is sharper, while for small values of $p$, bound $\mathcal N_2$ is sharper.
\end{remark}

The extended Newton polytope description will be used to derive exact algorithms for the approximate TIP, when the values of $p,m,n$ are small.

\textbf{The output space representation}: 
For solving the TIP, it is useful to consider directly the set of attainable points in the output space,
\[
\mathcal S
=
\left\{
\mathbf A_T\boxplus(\mathbf A_L\mathbf x):
\mathbf x\in\mathbb R^p
\right\}.
\]

If \(\mathbf A_L\) has full row rank, then
\(\operatorname{Col}(\mathbf A_L)=\mathbb R^m\), and hence
\[
\mathcal S
=
\mathcal S'
:=
\left\{
\mathbf A_T\boxplus\mathbf z:
\mathbf z\in\mathbb R^m
\right\}
=
\mathbf G(\mathbb R^m).
\]
The set \(\mathcal S'\) is a finitely generated max-plus cone, of the type studied in
\cite{gaubert2007minkowski,gaubert2011minimal}. Although its geometry may be combinatorially complicated, its projection in the \(\ell_\infty\) norm is available explicitly, as described in Subsection~\ref{Max_plus_sol}. This observation motivates the approximation method introduced in Subsection~\ref{sec:double-projection}.

For a general matrix \(\mathbf A_L\), however,
$
\mathcal S
=
\mathbf G\bigl(\operatorname{Col}(\mathbf A_L)\bigr)
\subseteq
\mathcal S',$
and the ordinary linear constraint on the intermediate variable may substantially alter the geometry of the attainable output set. The following example illustrates this difference.

\begin{example}

Let
\[
\mathbf A_T=
\begin{bmatrix}
0 & 0.5 & 0.1 & 0.5\\
1 & 0.5 & 0.6 & 0\\
0 & 0.1 & 0.4 & 0.5
\end{bmatrix},
\qquad
\mathbf A_L=
\begin{bmatrix}
-2 & -2 & -1\\
1 & 2 & 0\\
-2 & -1 & -2\\
1 & 0 & 1
\end{bmatrix}.
\]

Since \(\mathcal S'\) is a max-plus cone, it is invariant under translations in the direction of the all-ones vector:
\[
\mathbf y\in\mathcal S'
\quad\Longrightarrow\quad
\mathbf y+t\mathbf 1\in\mathcal S',
\qquad t\in\mathbb R.
\]
It can therefore be represented projectively by the two-dimensional set
\[
\mathcal S'_0
=
\left\{
(y_1-y_3,y_2-y_3):
(y_1,y_2,y_3)\in\mathcal S'
\right\}.
\]

The constrained set \(\mathcal S\) does not generally inherit this translation invariance. In particular, for the matrix \(\mathbf A_L\) above,
$
\mathbf 1\notin\operatorname{Col}(\mathbf A_L).
$
Consequently, the centered horizontal sections
\[
\mathcal S_c
=
\left\{
(y_1-y_3,y_2-y_3):
(y_1,y_2,y_3)\in\mathcal S,\quad y_3=c
\right\}
\]
may depend on the level \(c\).
Figure~\ref{TheSetS} shows these sections for several values of \(c\). Each section satisfies
$\mathcal S_c\subseteq\mathcal S'_0,$
but the attainable portion of the ambient tropical image changes with \(c\). In this example the lower sections are initially empty or highly restricted, and, as \(c\) increases, they occupy progressively larger portions of \(\mathcal S'_0\).\hfill $\vartriangle$

\begin{figure}
    \centering
    \includegraphics[width=0.8\textwidth]{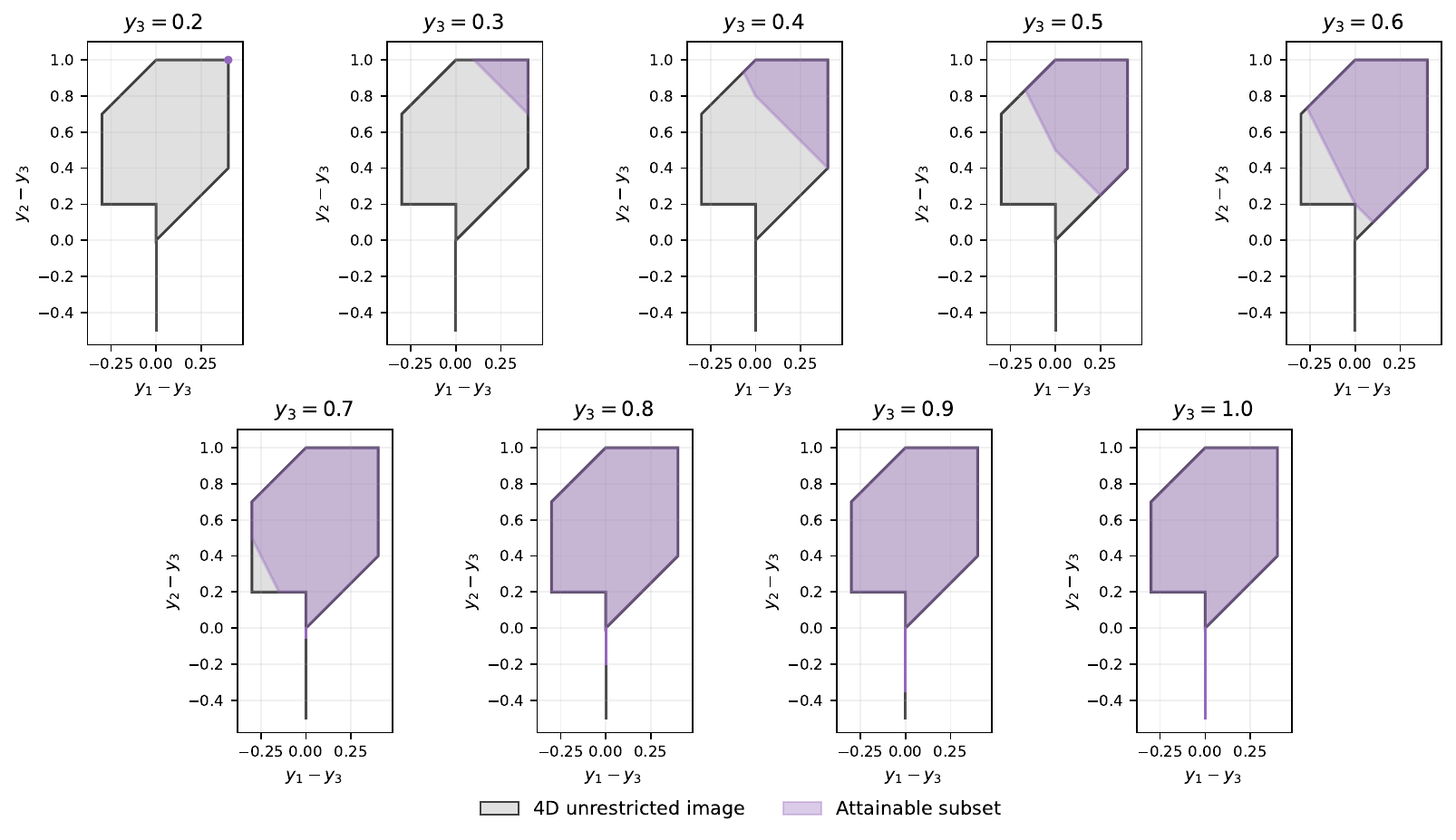}
    \caption{Centered horizontal sections \(\mathcal S_c\) of the constrained attainable set. The gray region is the projective max-plus image \(\mathcal S'_0\), while the colored region is the attainable subset \(\mathcal S_c\). The dependence on \(c\) reflects the fact that \(\operatorname{Col}(\mathbf A_L)\) is not invariant under translations in the \(\mathbf 1\)-direction.}
    \label{TheSetS}
\end{figure}

\end{example}

\subsection{An Upper Bound on the Approximate TIP}
We then derive an upper bound for the value of the approximate TIP in the $\infty$-norm  using the non-expansiveness of the max-plus maps. To do so we introduce the $\infty$-norm set distance $$d_\infty(K_1,K_2)=\inf_{z_1\in K_1,z_2\in K_2}\|z_1-z_2\|_\infty.$$

\begin{proposition}[Face-based upper bound for approximate TIP] \label{Upper_bound}
Let
\[
\hat z = A_T^\star \boxplus' y,
\qquad
\bar y = A_T \boxplus \hat z,
\qquad
\gamma^\star := \frac{1}{2}\|y-\bar y\|_\infty,
\]
and define
$
\mathcal Z_{\bar y}:=SOL(A_T,\bar y),$ $V := \operatorname{Col}(A_L).$
Then the optimal value of the TIP in the $\infty $ norm, 
$v^\star := \inf_{z\in V} \|y-A_T\boxplus z\|_\infty $ satisfies
\[
\gamma^\star
\le
v^\star
\le
\gamma^\star
+
d_\infty
\left(
V,
\mathcal Z_{\bar y}+\gamma^\star \mathbf 1
\right).
\]

Moreover, if
$\mathcal Z_{\bar y}= \bigcup_{J\in\mathcal C_{\min}} F_J$, 
where $\mathcal C_{\min}$ denotes the family of inclusion-minimal
coverings, then
\[
d_\infty
\left(
V,
\mathcal Z_{\bar y}+\gamma^\star \mathbf 1
\right)
=
\min_{J\in\mathcal C_{\min}}
d_\infty
\left(
V,
F_J+\gamma^\star \mathbf 1
\right).
\]
\end{proposition}

\begin{proof}
The quantity $\gamma^\star$ is the optimal value of the unconstrained
max-plus regression problem
$\inf_{z\in\mathbb R^m}\|y-A_T\boxplus z\|_\infty,$ and therefore $\gamma^\star \le v^\star$. 
For $s\in\mathcal Z_{\bar y}$ we have \[
A_T\boxplus
\left(
s+\gamma^\star \mathbf 1
\right)
=
\bar y+\gamma^\star \mathbf 1.
\]
But, 
$\left\|
y-
\left(
\bar y+\gamma^\star \mathbf 1
\right)
\right\|_\infty
=
\gamma^\star
$ and max-plus matrix multiplication is nonexpansive in the
$\infty$ norm. Hence, for every $z\in V$,  $s\in\mathcal Z_{\bar y}$ it holds
\[
\begin{aligned}
\|y-A_T\boxplus z\|_\infty
&\le
\left\|
y-
A_T\boxplus
\left(
s+\gamma^\star\mathbf 1
\right)
\right\|_\infty
+
\left\|
A_T\boxplus z
-
A_T\boxplus
\left(
s+\gamma^\star\mathbf 1
\right)
\right\|_\infty
\le
\gamma^\star
+
\left\|
z-s-\gamma^\star\mathbf 1
\right\|_\infty.
\end{aligned}
\]
Taking the infimum over $z\in V$ and $s\in\mathcal Z_{\bar y}$ yields
\[
v^\star
\le
\gamma^\star
+
d_\infty
\left(
V,
\mathcal Z_{\bar y}+\gamma^\star\mathbf 1
\right).
\]

Finally, since
$ \mathcal Z_{\bar y}+\gamma^\star\mathbf 1 = \bigcup_{J\in\mathcal C_{\min}} \left(F_J+\gamma^\star\mathbf 1 \right), $ the distance to this union is
\[
d_\infty
\left(
V,
\mathcal Z_{\bar y}+\gamma^\star\mathbf 1
\right)
=
\min_{J\in\mathcal C_{\min}}
d_\infty
\left(
V,
F_J+\gamma^\star\mathbf 1
\right),
\]
which completes the proof.
\end{proof}

Corollary  \ref{SolutionBounds} provides a probabilistic
lower bound for the event
\[
d_\infty\left(V,F_J+\gamma^\star\mathbf 1\right)=0.
\]
Combining this result with Proposition \ref{Upper_bound} yields the following
dimension-based bound.
\begin{corollary}[Dimension-based probability bound]
\label{Coroll:Inf_Dist}
Let
$\hat{\mathbf z} ,\bar{\mathbf y}
,\gamma^\star$ as before 
and let
\[
v^\star
=
\inf_{\mathbf x\in\mathbb R^p}
\left\|
\mathbf y-
\mathbf A_T\boxplus(\mathbf A_L\mathbf x)
\right\|_\infty .
\]
be the optimal value and 
$V=\operatorname{Col}(\mathbf A_L)$  be a uniformly random 
$p$-dimensional subspace of $\mathbb R^m$.
If \(n<p<m\), then
\[
\mathbb P\!\left(v^\star=\gamma^\star\right)
\ge
1-
2^{-(m-n-1)}
\sum_{\ell=0}^{m-p-1}
\binom{m-n-1}{\ell}.
\]
If additionally $2p>n+m-1$ we have 
\[
\mathbb P\!\left(v^\star=\gamma^\star\right)
\ge 1-
\exp\left(
-\frac{(2p-m-n+1)^2}
{2(m-n-1)}
\right).
\]
\end{corollary}

The last corollary states that if $2p-m-n+1\gg0$ then, with high probability, the approximate TIP in the $\infty$-norm 
attains the same optimal approximation error as the unconstrained max-plus problem

\subsection{The Case Where $V$ is a Sublattice}

\label{sec:sublattice-tip}

A particularly simple solvability criterion is obtained when the
intermediate linear space
$
V=\operatorname{Col}(\mathbf A_L)
$ is a majorizing vector sublattice. In this case, for every 
\(\hat{\mathbf z}\in\mathbb R^m\), the set
$
\{\mathbf z\in V:\mathbf z\leq \hat{\mathbf z}\}
$
admits a greatest element.

Let
$
\hat{\mathbf z}
=
\mathbf A_T^\star\boxplus'\mathbf y
$
and denote by
\[
\mathbf z^\star
=
\bigvee\{\mathbf z\in V:\mathbf z\le  \hat{\mathbf{z}}\}
\]
the greatest feasible intermediate vector. By residuation,
\[
\mathbf A_T\boxplus\mathbf z\le \mathbf y
\iff
\mathbf z\le \hat{\mathbf{z}},
\]
and therefore
$
\mathbf A_T\boxplus\mathbf z^\star
\le
\mathbf y.
$

\begin{proposition}
\label{prop:sublattice-tip}
Assume that \(V=\operatorname{Col}(\mathbf A_L)\) is a majorizing vector sublattice, and let
$\hat{\mathbf z}$, $\mathbf z^\star$, as before. 
 Then:
\begin{itemize}
    \item[(i)] The exact TIP is solvable if and only if
    $
    \mathbf A_T\boxplus\mathbf z^\star=\mathbf y.
    $

    \item[(ii)] For \(\varepsilon\ge0\), define
    \[
    \mathbf z^\star(\varepsilon)
    :=
    \bigvee\left\{
    \mathbf z\in V:
    \mathbf z\le
    \hat{\mathbf z}+\varepsilon\mathbf 1
    \right\}.
    \]
    Then,
    $
    \min_{\mathbf x\in\mathbb R^p}
    \left\|
    \mathbf y-
    \mathbf A_T\boxplus(\mathbf A_L\mathbf x)
    \right\|_\infty
    \le \varepsilon,
    $ 
    if and only if
    $
    \mathbf A_T\boxplus\mathbf z^\star(\varepsilon)
    \ge
    \mathbf y-\varepsilon\mathbf 1.
    $
    Consequently, the optimal value for the \(\infty\)-norm cost is
    \[
    \varepsilon^\star
    =
    \inf\left\{
    \varepsilon\ge0:
    \mathbf A_T\boxplus\mathbf z^\star(\varepsilon)
    \ge
    \mathbf y-\varepsilon\mathbf 1
    \right\}.
    \]
    \end{itemize}
\end{proposition}

\begin{proof}
If
$\mathbf A_T\boxplus\mathbf z^\star=\mathbf y$,
then \(\mathbf z^\star\in V\), so there exists \(\mathbf x\) such that
\(\mathbf A_L\mathbf x=\mathbf z^\star\), which gives an exact
solution.

Conversely, suppose that an exact solution
\(\bar{\mathbf x}\) exists, and let
$
\bar{\mathbf z}
=
\mathbf A_L\bar{\mathbf x}$.
Then $ \bar{\mathbf z}
\le
\mathbf z^\star$, and the monotonicity of the max-plus map yields
\[
\mathbf y
=
\mathbf A_T\boxplus\bar{\mathbf z}
\le
\mathbf A_T\boxplus\mathbf z^\star
\le
\mathbf y,
\]
and therefore $ {\mathbf z}^\star$ is a solution.

For part~(ii), suppose first that there exists
\(\bar{\mathbf x}\) such that, with
\(\bar{\mathbf z}=\mathbf A_L\bar{\mathbf x}\),
\[
\left\|
\mathbf y-
\mathbf A_T\boxplus\bar{\mathbf z}
\right\|_\infty
\le\varepsilon.
\]
Then
$
\mathbf A_T\boxplus\bar{\mathbf z}
\le
\mathbf y+\varepsilon\mathbf1.$ By residuation,
\[
\bar{\mathbf z}
\le
\mathbf A_T^\star\boxplus'
(\mathbf y+\varepsilon\mathbf1)
=
\hat{\mathbf z}+\varepsilon\mathbf1.
\]
Since \(\bar{\mathbf z}\in V\), maximality of
\(\mathbf z^\star(\varepsilon)\) gives
$
\bar{\mathbf z}
\le
\mathbf z^\star(\varepsilon).
$
Therefore,
\[
\mathbf y-\varepsilon\mathbf1
\le
\mathbf A_T\boxplus\bar{\mathbf z}
\le
\mathbf A_T\boxplus\mathbf z^\star(\varepsilon).
\]

Conversely, suppose that
$
\mathbf A_T\boxplus\mathbf z^\star(\varepsilon)
\ge
\mathbf y-\varepsilon\mathbf1.$ 
By definition, $\mathbf z^\star(\varepsilon) \le \hat{\mathbf z}+\varepsilon\mathbf1,$ and hence
$
\mathbf A_T\boxplus\mathbf z^\star(\varepsilon)
\le
\mathbf y+\varepsilon\mathbf1.
$
Thus
\[
\mathbf y-\varepsilon\mathbf1
\le
\mathbf A_T\boxplus\mathbf z^\star(\varepsilon)
\le
\mathbf y+\varepsilon\mathbf1,
\]
so
\[
\left\|
\mathbf y-
\mathbf A_T\boxplus\mathbf z^\star(\varepsilon)
\right\|_\infty
\le\varepsilon.
\]
Since \(\mathbf z^\star(\varepsilon)\in V\), it is attained as
\(\mathbf z^\star(\varepsilon)=\mathbf A_L\mathbf x\) for some
\(\mathbf x\).
\end{proof}

\begin{remark}
The majorizing vector-sublattice assumption is quite restrictive as discussed in Subsection \ref{Lattice_TH_sect}. Nevertheless, this case is useful because it provides
a direct analogue of the greatest-subsolution construction from max-plus residuation within the constrained space \(V\).
\end{remark}

\begin{example}
Consider the problem with
\[
\mathbf  A_L=
\begin{bmatrix}
1&0\\
2&0\\
0&1\\
0&3
\end{bmatrix},\qquad \mathbf A_T=
\begin{bmatrix}
0&-\infty&0&-\infty\\
-\infty&0&-\infty&0
\end{bmatrix}, \qquad \mathbf y=\begin{bmatrix}
1\\3/2
\end{bmatrix}.
\] 
Then, $\mathbf  A_L\mathbf  x=(x_1,2x_1,x_2,3x_2)$, $V$ is a majorizing sublattice, and $\mathbf F(\mathbf x) = \begin{bmatrix}
\max(x_1,x_2)\\
\max(2x_1,3x_2)
\end{bmatrix}$. 
Then, $\hat{\mathbf {z}}=\mathbf A_T^\star\boxplus'\mathbf y=\begin{bmatrix}
1&3/2&1&3/2
\end{bmatrix}^T$. Now, this point does not belong to the subspace $V$. The greatest point in  $V$ that is less than or equal to $\hat{\mathbf {z}}$ (exists due to the fact that $V$ is a majorizing sublattice) is 
$\mathbf z^\star=
\begin{bmatrix}
3/4&3/2&1/2&3/2
\end{bmatrix}^T.$ Now, since $\mathbf A_T\boxplus\mathbf z^\star\neq \mathbf y$, the exact TIP has no solution. Then, part (ii) of the proposition can be used to compute the infinity norm optimal approximate solution. Let us first compute $\mathbf z^\star(\varepsilon)$. 
The maximum values of $x_1,x_2$ that satisfy the constraints are $x_1(\varepsilon)=\min(1+\varepsilon,3/4+\varepsilon/2)$ and $x_2(\varepsilon)=\min(1+\varepsilon,1/2+\varepsilon/3)$. 
Then 
\[
\mathbf A_T\boxplus \mathbf z^\star(\varepsilon)
=
\begin{bmatrix}
\frac34+\frac{\varepsilon}{2}\\[1mm]
\frac32+\varepsilon
\end{bmatrix}.
\]
The condition from Proposition \ref{prop:sublattice-tip} is $\mathbf  A_T\boxplus \mathbf  z^\star(\varepsilon)\ge \mathbf y-\varepsilon\mathbf1.$ The smallest value of $\varepsilon$ for which this condition holds is $\varepsilon^\star=\frac{1}{6}.$
At the optimum,
\[
\mathbf x^\star=
\begin{bmatrix}
5/6\\5/9
\end{bmatrix},
\qquad
\mathbf A_T\boxplus(\mathbf A_L\mathbf x^\star)
=
\begin{bmatrix}
5/6\\5/3
\end{bmatrix},
\]
whose error from \(\mathbf y=(1,3/2)^\top\) is exactly \(1/6\) in both coordinates.
\hfill $\vartriangle$

\end{example}

\section{Algorithms for the Tropical Inversion Problems}
\label{sec:approx-algorithms}

We describe some algorithms for the TIPs. The first  solves the exact feasibility problem by enumerating maximal faces of the associated max-plus solution set. The second computes a global optimum of the approximate TIP by enumerating the linearity regions of the mixed tropical-linear map. We then present two inexpensive approximation methods: a projection-based initialization and a proximal active-set refinement.

\subsection{Exact Algorithms}
\label{ExactAlgos}
We then describe a simple algorithm for solving the exact TIP $\mathbf{A}_T\boxplus (\mathbf A_L\mathbf x)=\mathbf y$. The idea is to use \eqref{eq:mixed_solution_union}, that is, enumerate the maximal faces of the solution set of the corresponding max-plus equation $\mathbf{A}_T\boxplus \mathbf z=\mathbf y $ and check whether any maximal faces intersect $V=\operatorname{Col}(\mathbf A_L).$

A simple depth-first enumeration can be used to generate the maximal faces.
Starting from the empty set, the equations $i=1,\ldots,n$ are processed sequentially and, whenever the current set $J$ does not yet cover equation $i$, one branches over all $j$ such that $i\in M_j$ by replacing $J$ with $J\cup\{j\}$.
Each leaf corresponds to a complete cover and hence to a face $F_J$.
The procedure generates all inclusion-minimal covers, but may also generate
non-minimal covers when the saturation sets $M_j$ are not singletons, as may
occur in nongeneric configurations.
 
So an exact algorithm is the following:
\begin{itemize}
    \item[1] Check whether $
    \mathbf{A}_T
    \boxplus
    \left(
    \mathbf{A}_T^\star\boxplus' \mathbf{y}
    \right)
    =
    \mathbf{y}$. If yes,  go to Step 2. Else halt.
\item[2]     Check whether the LP    $\mathbf{A}_L\mathbf{x}
    \leq
    \mathbf{A}_T^\star\boxplus' \mathbf{y},
    $ is feasible. If yes, go to Step 3. Otherwise, halt
    \item[3] For all faces produced with the procedure above, examine if they intersect $V$, solving an LP. 

\end{itemize}

Depending on whether we would like to  find one solution or all solutions of the TIP, we can stop once a solution is found. 

\begin{remark}
Note that enumerating the maximal faces can be easier than enumerating the linear regions of $\mathbf G (\mathbf z)=\mathbf A_T\boxplus\mathbf{z}$. 
\end{remark}

\subsection{Exact Region-Enumeration Algorithm for Approximate TIP}

We next present a simple algorithm for solving exactly the approximate TIP
\eqref{AppcxTIP}. If we restrict \eqref{AppcxTIP} to a linearity
polyhedron, the corresponding problem becomes convex. Hence, the original
problem can be decomposed into a finite collection of convex problems,
although their number can be large.

To identify the linearity polyhedra, we use a recursive computation of
$\operatorname{ENewt}^{\mathrm{tot}}$ in \eqref{MinkSum}. In particular,
the extended Newton polytopes are added one at a time and, after each
Minkowski sum, a convex-hull computation is used to simplify the resulting
polytope. Suppose that
\[
\operatorname{ENewt}^{1:k}:=\operatorname{ENewt}(p_1)\oplus\cdots\oplus\operatorname{ENewt}(p_k)
\]
has already been computed. Each vertex of its upper hull is stored together
with the corresponding partial active pattern $(j_1,\ldots,j_k)$. For each
such vertex, we add each vertex of $\operatorname{ENewt}(p_{k+1})$,
generating candidate vertices of
$\operatorname{ENewt}^{1:k+1}$.
A new convex-hull computation is then performed, and only the vertices of
the upper hull are retained together with their active-pattern labels.

Each retained upper vertex is associated with an active pattern
\[
\boldsymbol{\pi}=(\pi(1),\ldots,\pi(n)),
\]
where $\pi(i)$ is the index $j$ that achieves the maximum in $[\mathbf A_T]_i\boxplus  (\mathbf A_L \mathbf x)=\max_j\{[ A_T]_{ij}+[\mathbf A_L \mathbf x]_j\}$. 

Let $\mathbf I_{\boldsymbol{\pi}}$ denote the corresponding selection
matrix and define
\[
[\mathbf b_{\boldsymbol{\pi}}]_i
=
A_{T,i\pi(i)}.
\]
On the corresponding linearity polyhedron
$\mathcal R_{\boldsymbol{\pi}}$, the complete map is affine and satisfies
\begin{equation}
\label{LinForm}
F(\mathbf x)
=
\mathbf I_{\boldsymbol{\pi}}\mathbf A_L\mathbf x
+
\mathbf b_{\boldsymbol{\pi}}.
\end{equation}
The region itself is given by
\[
\mathcal R_{\boldsymbol{\pi}}
=
\left\{
\mathbf x:
A_{T,i\pi(i)}
+
[\mathbf A_L\mathbf x]_{\pi(i)}
\ge
A_{T,ij}
+
[\mathbf A_L\mathbf x]_j,
\quad
i=1,\ldots,n,\quad j=1,\ldots,m
\right\}.
\]

Therefore, for every retained active pattern, we solve the convex problem
\[
\min_{\mathbf x\in\mathcal R_{\boldsymbol{\pi}}}
\left\|
\mathbf y
-
\mathbf I_{\boldsymbol{\pi}}\mathbf A_L\mathbf x
-
\mathbf b_{\boldsymbol{\pi}}
\right\|.
\]
The minimum over all retained linearity polyhedra is the global optimum of
\eqref{AppcxTIP}. For the $2$-norm, each restricted problem is a
convex quadratic program, whereas for the $\infty$-norm it can be
formulated as a linear program.

\subsection{Projection-Based Approximation}
\label{sec:double-projection}

A natural first approximation is obtained by separating the two
operations appearing in the mixed tropical--linear map.

Recall that
$
\hat{\mathbf z}
=
\mathbf A_T^\star\boxplus'\mathbf y
\label{eq:alg-residual}
$
is the greatest vector satisfying
$\mathbf A_T\boxplus\mathbf z\leq \mathbf y.$
If \(\hat{\mathbf z}\) does not belong to
\(\operatorname{Col}(\mathbf A_L)\), we project it onto this ordinary
linear subspace. This gives
\begin{equation}
\mathbf x_{\mathrm{DP}}
=
\mathbf A_L^\dagger\hat{\mathbf z},
\label{eq:double-projection-x}
\end{equation}
where \(\mathbf A_L^\dagger\) denotes the Moore--Penrose
pseudoinverse. The corresponding intermediate vector is
\[
\mathbf z_{\mathrm{DP}}
=
\mathbf A_L\mathbf x_{\mathrm{DP}}
=
\mathbf A_L\mathbf A_L^\dagger\hat{\mathbf z}.
\]

Thus, the method first extracts the maximal information compatible
with the tropical inequality and subsequently enforces the ordinary
linear structure of the TIP.

The resulting approximate output is
\[
\hat{\mathbf y}_{\mathrm{DP}}
=
\mathbf A_T\boxplus
(\mathbf A_L\mathbf x_{\mathrm{DP}}).
\]

This procedure is inexpensive: apart from the computation of the
pseudoinverse, or an equivalent least-squares solve, it requires only
one dual max-plus matrix--vector multiplication.

\begin{remark}
For the \(\ell_\infty\) max-plus approximation problem, one may also
use the shifted vector
\begin{equation}
\hat{\mathbf z}_{\mathrm{unc}}
=
\hat{\mathbf z}
+
\frac{1}{2}
\left\|
\mathbf y-
\mathbf A_T\boxplus\hat{\mathbf z}
\right\|_\infty
\mathbf 1,
\label{eq:uncorrected-residual}
\end{equation}
followed by the same ordinary projection. This gives the
unconstrained variant of the projection method.
\end{remark}

\subsection{Proximal Active-Set Algorithm}
\label{sec:proximal-tip}

The previous methods separate the tropical and ordinary linear
operations. A more direct approach exploits the fact that the complete
map
$
F(\mathbf x)
=
\mathbf A_T\boxplus(\mathbf A_L\mathbf x)$
is piecewise affine.
Given a current iterate $\mathbf{x}^{(k)}$, let $\pi_k$
denote an active pattern, with ties broken randomly.
On the corresponding region, the map has the affine
representation \eqref{LinForm}.

This motivates the proximal iteration
\begin{equation}
\mathbf x^{(k+1)}
\in
\arg\min_{\mathbf x}
\left\|
\mathbf y-
\mathbf I_{\pi_k}\mathbf A_L\mathbf x
-
\mathbf b_{\pi_k}
\right\|_2^2
+
\rho_k
\left\|
\mathbf x-\mathbf x^{(k)}
\right\|_2^2,
\label{eq:proximal-tip}
\end{equation}
where \(\rho_k\geq0\) controls the size of the update.

For \(\rho_k>0\), the subproblem has the closed-form solution
\begin{align}
\mathbf x^{(k+1)}
={}&
\left(
\mathbf A_L^\top
\mathbf I_{\pi_k}^\top
\mathbf I_{\pi_k}
\mathbf A_L
+
\rho_k\mathbf I
\right)^{-1}
~
\left[
\mathbf A_L^\top
\mathbf I_{\pi_k}^\top
(\mathbf y-\mathbf b_{\pi_k})
+
\rho_k\mathbf x^{(k)}
\right].
\label{eq:proximal-tip-closed}
\end{align}

The proximal term is particularly useful near boundaries between
active regions, where small perturbations may change the maximizing
indices. The method alternates between identifying an active
combinatorial pattern and solving the associated regularized linear
least-squares problem.

\begin{remark} 
We use the proximal term parameter $\rho_k$ to control the stepsize.
If the objective decreases, \(\rho_k\) is reduced (by a factor \(1.5\) in our implementation); otherwise the trial step is rejected and \(\rho_k\) is doubled.
\end{remark}

Note that we use this algorithm as a local heuristic and do not claim convergence to a global optimum.
In the numerical section, we investigate the initialization of the proximal scheme using the double projection method.

\section{Numerical Study}
\subsection{Combinatorial and Exact-Solvability Experiments}
\subsubsection{The Combinatorial Structure}

We first study the number of active linear regions of $\mathbf F(\mathbf x)$.
For various combinations of $p,m,n$ we generate 100 independent instances with i.i.d. standard Gaussian entries in $\mathbf A_T$ and $\mathbf A_L$.
Table \ref{tab:region-counts} reports the empirical number of full-dimensional linearity regions of F, together with the tropical-arrangement bound $\mathcal N_1$ and general maxout upper bound $\mathcal N_2$, as described in Proposition \ref{Prop:number_of_regions}.
\begin{table}[t]
\centering
\caption{Number of Linear Regions, and the upper bounds of Proposition \ref{Prop:number_of_regions}}
\label{tab:region-counts}
\begin{tabular}{ccc|rrrrr|rr}
\toprule
$p$ & $m$ & $n$
& Mean & Std. & Median & Min & Max
& $\mathcal N_1$ & $\mathcal N_2$ \\
\midrule
2 &  5 & 2 &  10.81 &  1.62 &  11   &   7 &  14 &   \textbf {15} &    25 \\
3 &  5 & 2 &  14.30 &  0.98 &  14   &  10 &  15 &   \textbf {15} &    25 \\
1 &  7 & 7 &  17.62 &  2.27 &  18   &  13 &  23 & 1716 &    \textbf {43} \\
3 &  6 & 3 &  43.48 &  4.86 &  44   &  24 &  51 &   \textbf {56} &   216 \\
3 & 20 & 2 &  62.48 &  8.92 &  62   &  41 &  86 &  \textbf {210} &   400 \\
2 &  7 & 6 &  90.28 & 13.05 &  90   &  59 & 124 &  924 &   \textbf {577} \\
3 & 10 & 4 & 178.81 & 22.68 & 180   & 110 & 237 &  \textbf {715} &  3439 \\
5 & 10 & 3 & 189.55 & 12.04 & 191.5 & 143 & 209 &  \textbf {220} &  1000 \\
3 & 15 & 4 & 278.89 & 38.56 & 284   & 188 & 371 & \textbf {3060} & 12209 \\
\bottomrule
\end{tabular}
\end{table}

Observe that both bounds $\mathcal{N}_1$ and $\mathcal{N}_2$ can be loose. Furthermore, the dimension $p$ of the $\mathbf x$-space plays a significant role. For small $p$ the bound $\mathcal N_1$ can be very loose, while for $p=m$ it becomes sharper. Finally, the shared-slope structure produces considerably fewer regions than unrestricted maxout in many cases.

\subsubsection{Exact TIP}

For the exact TIP, we use the algorithm of Subsection \ref{ExactAlgos}. We sample the entries of matrices $\mathbf A_T, \mathbf A_L$ and vectors $\mathbf y$ from the standard normal. Table  \ref{tab:exact-tip-attrition} shows 1000 samples for several combinations of $p,m,n$ and the number of samples that do not pass steps $1-3$ of the algorithm. In particular, Fail 1 denotes instances failing the max-plus consistency condition; Fail 2 denotes instances failing necessary condition (ii); and Fail 3 denotes instances satisfying both necessary conditions for which the TIP nevertheless has no solution. 

We observe that the average number of maximal faces is primarily controlled by \((m,n)\), whereas increasing \(p\) strongly increases the probability that one of those faces intersects \(\operatorname{Col}(\mathbf A_L)\).

\begin{table}[t]
\centering
\caption{Performance of the exact TIP algorithm over $1000$ independent
Gaussian instances.}
\label{tab:exact-tip-attrition}
\begin{tabular}{ccc|rrrr|rrrr}
\toprule
$p$ & $m$ & $n$
& Avg.\ $N_F$ & Median & Min & Max
& Fail 1 & Fail 2 & Fail 3 & Exact \\
\midrule
3  & 10 & 2 &  18.33 &  21 &  9 &  25 & 179 & 705 & 24 &  92 \\
4  & 10 & 2 &  18.35 &  21 &  9 &  25 & 184 & 561 & 30 & 225 \\
4  & 10 & 3 &  21.00 &  20 &  8 &  36 & 520 & 343 & 43 &  94 \\
3  & 10 & 3 &  21.22 &  20 &  8 &  36 & 510 & 449 & 30 &  11 \\
10 & 20 & 3 & 146.36 & 144 & 18 & 294 & 330 & 306 & 21 & 343 \\
8  & 20 & 3 & 146.43 & 144 & 18 & 294 & 355 & 517 & 28 & 100 \\
5  & 20 & 3 & 151.25 & 156 & 18 & 294 & 350 & 640 &  4 &   6 \\
\bottomrule
\end{tabular}
\end{table}

\subsection{Approximate Algorithms}

We next compare the global region-enumeration solver with Double Projection (DP) and the proximal active-set method. For the proximal solver, we look at two variants: random initialization (Prox-Rand) and initialization from the DP solution. All entries of \(\mathbf A_T\), \(\mathbf A_L\), and \(\mathbf y\) are independently sampled from a standard Gaussian distribution. Unless otherwise stated, each entry in Table 3 is the mean Euclidean approximation error over 100 independent instances.

\begin{table}[t]
\centering
\caption{Mean $2$-norm approximation error for the exact region-enumeration
solver, double projection (DP), and the  proximal local solver
initialized either randomly (Prox-Rand) or by DP (Prox-DP).}
\label{tab:tip-proximal-comparison}
\begin{tabular}{ccc|rrrr}
\toprule
$p$ & $m$ & $n$
& Exact & DP & Prox-Rand & Prox-DP \\
\midrule
1 & 10 & 2  & 2.188 & 2.392 & 2.198 & \textbf{2.194} \\
2 &  5 & 3  & 1.798 & 2.375 & \textbf{1.938} & \textbf{1.938} \\
3 &  6 & 3  & 1.260 & 2.043 & 1.660 & \textbf{1.542} \\
3 &  5 & 3  & 1.041 & 1.837 & 1.470 & \textbf{1.335} \\
4 &  5 & 4  & 1.180 & 1.946 & 1.607 & \textbf{1.413} \\
3 &  3 & 10 & 3.096 & 5.268 & 3.298 & \textbf{3.179} \\
3 & 10 & 3  & 2.421 & 2.940 & 2.554 & \textbf{2.531} \\
5 & 10 & 3  & 1.232 & 2.440 & 1.981 & \textbf{1.873} \\
7 & 10 & 3  & 0.467 & 1.990 & 1.575 & \textbf{1.354} \\
8 & 15 & 5  & --    & 3.688 & 2.956 & \textbf{2.918} \\
5 & 15 & 8  & --    & 5.516 & 4.644 & \textbf{4.639} \\
\bottomrule
\end{tabular}
\end{table}

The proximal refinement improves substantially over the DP initialization in all tested configurations. Moreover, Prox-DP generally outperforms Prox-Rand, although the difference becomes small for some of the larger systems, indicating that the proximal iteration is relatively robust to initialization. For configurations where exhaustive region enumeration remains computationally practical, it provides a global benchmark. The gap between the proximal and global solutions tends to increase as the dimension of the input space grows relative to the number of outputs, reflecting the increasing number of competing affine regions. For the two largest configurations, exhaustive enumeration was not performed because of the large number of potential linearity regions.

\subsection{Evaluating Probabilistic Bounds}

\begin{figure} 
    \centering
    \includegraphics[width=0.8\textwidth]{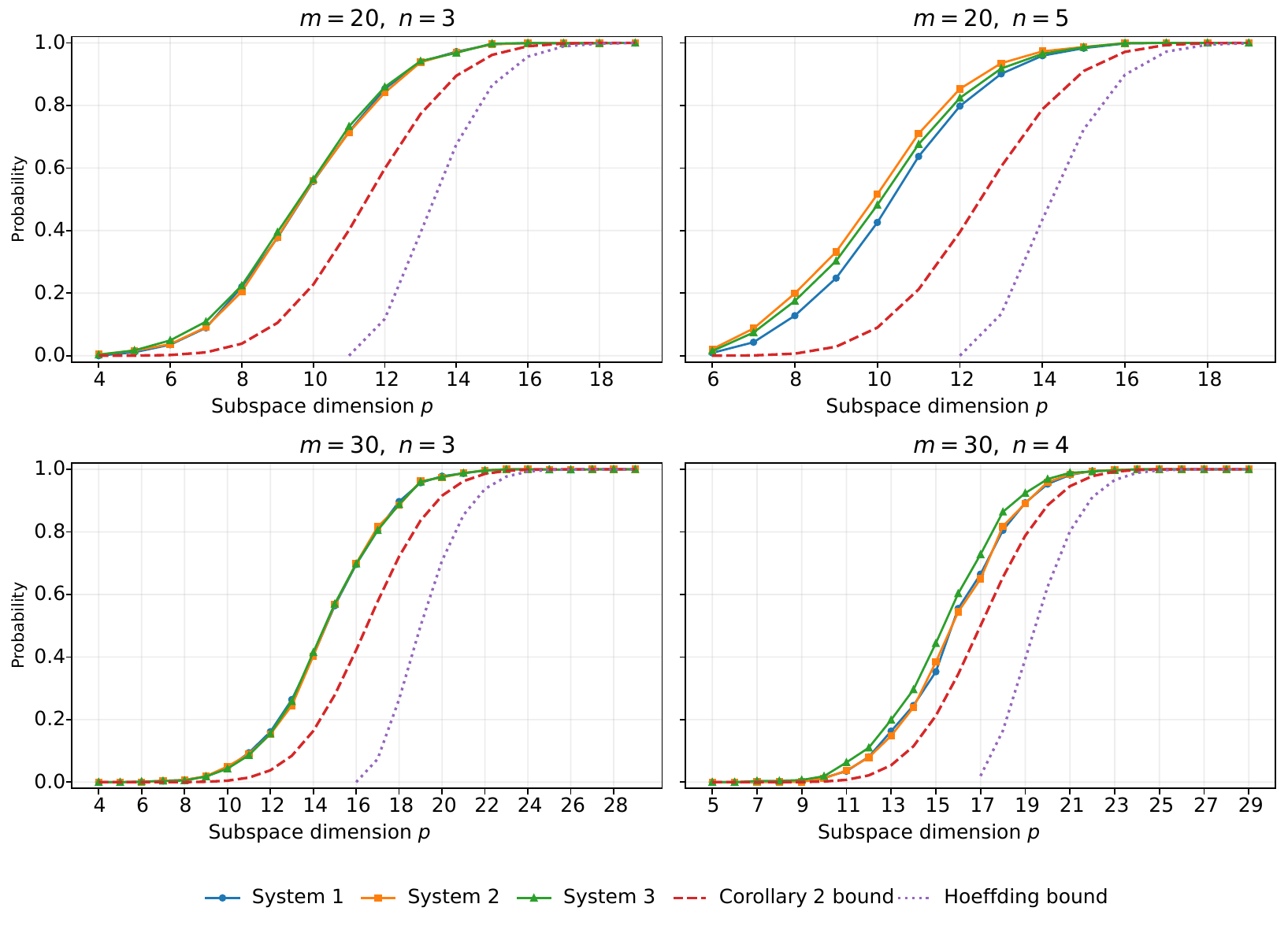}
    \caption{The relative frequency of solvable TIPs, and the lower bounds of Corollary \ref{SolutionBounds} }
    \label{Hoef_curve}
\end{figure}

We then examine the tightness of the bounds in Corollaries
\ref{SolutionBounds} and \ref{Coroll:Inf_Dist} numerically. To do so,
for each pair $(m,n)$, we generate three max-plus systems by sampling
$\mathbf A_T$ and $\mathbf z_0$ with i.i.d.\ standard Gaussian entries
and setting
$\mathbf y=\mathbf A_T\boxplus\mathbf z_0$,
so that the max-plus equation is solvable by construction. For each
system, the inclusion-minimal coverings and the corresponding maximal
faces are computed once. Then, for each $p=n+1,\ldots,m-1$, we generate
$1000$ uniformly random $p$-dimensional  subspaces 
$V\subseteq\mathbb R^m$ and record the fraction for which the exact TIP
is solvable. The same collection of random subspaces is used for the
three systems at each value of $p$. Figure \ref{Hoef_curve} compares these empirical
probabilities with the dimension-based bound and its Hoeffding relaxation.

The empirical curves are remarkably consistent across the three systems,
despite potentially large differences in the number of maximal faces.
This suggests that the solvability transition is driven mainly by the
ambient dimensions $(m,n,p)$ rather than by the detailed combinatorial
structure of a particular max-plus instance. The bound of Corollary
\ref{SolutionBounds} follows this transition closely, while the
Hoeffding relaxation is more conservative near the threshold and becomes
increasingly accurate as $p$ grows.

 We then turn to a different experiment. We consider the dimensions
$p=200$, $m=350$, and $n=50$, and generate one realization of
$\mathbf A_T$ and $\mathbf y$ with i.i.d.\ standard Gaussian entries.
For this fixed max-plus system, we compute
$\hat{\mathbf z}$, $\bar{\mathbf y}$, and $\gamma^\star$ as in
Corollary~\ref{Coroll:Inf_Dist}. In these dimensions, the number of
maximal faces of the corresponding max-plus solution set can be
prohibitively large.\footnote{For the instance considered here there
are approximately $10^9$ maximal faces. In the generic
singleton-saturation case, their number can be as large as
$7^{50}\simeq 1.8\cdot 10^{42}$. Indeed, since $m/n=350/50=7$, the
maximum is attained when each of the $50$ rows is saturated by exactly
$7$ coordinates. A minimal covering then selects one of these $7$
coordinates for each row, yielding $7^{50}$ maximal faces.}

\begin{figure} 
    \centering
    \includegraphics[width=0.5\textwidth]{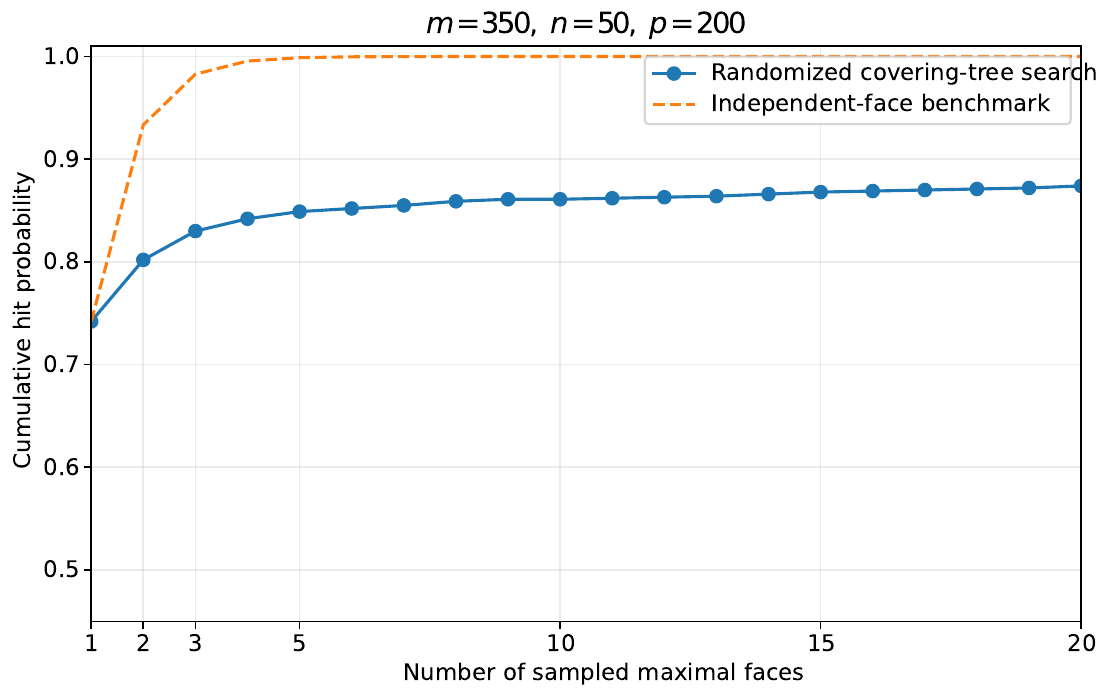}
    \caption{ Empirical cumulative probability that a certificate  $V\cap(F_J+\gamma^\star\mathbf 1)\neq\emptyset$ is found within the first \(k\) sampled maximal faces. }
    \label{PRop5Curves}
\end{figure}

We then sample $1000$ matrices $\mathbf A_L$ with i.i.d.\ standard
Gaussian entries, so that each
$V=\operatorname{Col}(\mathbf A_L)$ is a uniform random
$p$-dimensional subspace of $\mathbb R^m$. For each such subspace, we
perform a randomized search on the covering tree. At every iteration,
an inclusion-minimal covering $J$ is generated and the corresponding
translated maximal face
$F_J+\gamma^\star\mathbf 1$
is tested for intersection with $V$. The search stops as soon as
$V\cap\left(F_J+\gamma^\star\mathbf 1\right)\neq\emptyset,$
since, by Proposition~\ref{Upper_bound}, this certifies that
$v^\star=\gamma^\star$. We record the cumulative fraction of trials for
which such a certificate is found after testing
$1,2,\ldots,20$ randomly generated maximal faces. The results shown in Figure \ref{PRop5Curves}  indicate substantial dependence between the intersection events. Consequently, the number
of maximal faces is not necessarily a good predictor of the existence of
a solution attaining the same $\ell_\infty$ approximation error as the
unconstrained max-plus problem, as characterized in
Corollary~\ref{Coroll:Inf_Dist}. 

\section{Applications}
\subsection{Estimating the State of a Road Network}

In this subsection, we give an application to road-network state estimation. We note that shortest-path problems on networks with parameter-dependent edge weights have been studied in \cite{joswig2022parametric}. We assume that we have access to the latencies of the shortest paths of a collection of origin--destination pairs in a network. Assuming that the latency of each link depends linearly on a small number of latent parameters, the problem of estimating the state of the network from these end-to-end measurements can be formulated as a Tropical Inversion Problem.

Consider a directed graph $\mathcal{G}=(\mathcal{V},\mathcal{E})$, and let
$x\in\mathbb{R}^p$ denote a low-dimensional latent state of the network. The latency of an edge $e\in\mathcal{E}$ is modeled as
\[
    \ell_e(x)=b_e+a_e^\top x,
\]
where $b_e\in\mathbb{R}$ is a nominal latency and $a_e\in\mathbb{R}^p$ describes the sensitivity of the edge to the latent state. For a path $P$, its total latency is therefore affine in $x$,
\[
    \ell_P(x)
    =
    \sum_{e\in P}\ell_e(x)
    =
    \beta_P+\alpha_P^\top x,
\]
where $\beta_P:=\sum_{e\in P} b_e,
    \qquad
    \alpha_P:=\sum_{e\in P} a_e$.

For an origin--destination pair $(s_i,t_i)$, let $\mathcal{P}_i$ denote the collection of candidate paths connecting $s_i$ to $t_i$. The corresponding shortest-path latency is
\[
    d_i(x)
    =
    \min_{P\in\mathcal{P}_i}
    \left\{
        \beta_P+\alpha_P^\top x
    \right\}.
\]
Hence, $d_i$ is a concave piecewise-affine function of the latent state. After changing signs,
$
    -d_i(x)
    =
    \max_{P\in\mathcal{P}_i}
    \left\{
        -\beta_P-\alpha_P^\top x
    \right\},
$
and stacking the measurements for several origin--destination pairs gives a mixed tropical--linear map of the form
\[
    -d(x)=A_T\boxplus(A_Lx).
\]
Consequently, given noisy shortest-path observations
$y_i=d_i(x^\star)+\varepsilon_i$, the latent network state can be estimated by solving an approximate TIP problem
$    \text{minimize}_{x\in\mathbb{R}^p}
    \left\|
        -y-A_T\boxplus(A_Lx)
    \right\|_2$.
Thus, both the continuous network state and, implicitly, the active shortest path for each origin--destination pair are inferred from end-to-end latency measurements only.

To illustrate the formulation, we generated a directed network with $20$ nodes and $60$ links, with a latent state of dimension $p=5$. We selected $10$ origin--destination pairs and retained three candidate paths for each pair, leading to a tropical map with $30$ affine terms and $4726$ linearity regions. The regions were enumerated once and subsequently reused for multiple observations of the same network. For $100$ independently generated latent states with additive Gaussian measurement noise of standard deviation $0.15$, the exact region-enumeration solver achieved a mean state-estimation error
$0.243$. The active shortest-path pattern was recovered in $86\%$ of the instances. More importantly, when the estimated state was used to predict shortest paths for previously unseen origin--destination pairs, the mean travel-time error was $0.078$, while the shortest route was correctly identified in $97.2\%$ of the cases.

\subsection{Recommendation Systems }

Recommendation systems can naturally be formulated as matrix-completion problems, since only a small fraction of the user--item preference matrix is observed. Classical methods typically rely on low-rank matrix factorization. We explore instead tropical matrix factorization and a mixed tropical--linear factorization, corresponding respectively to the TMF and tropical compression problems.

We represent the implicit feedback by a partially observed matrix \(\mathbf Y\), where \(Y_{ij}=-1\) if user \(i\) has watched movie \(j\) and \(Y_{ij}=1\) otherwise. 
The formulation was evaluated in \cite{KorMarConf} on the MovieLens 100k and MovieLens 1M datasets using implicit feedback and an (80\%/10\%/10\%) training/validation/test split. Performance was measured using RMS prediction error and Hit Rate at 10 (HR@10). On MovieLens 100k, Tropical Matrix Factorization with (r=35) obtained an RMS error of (0.396) and HR@10 of (0.755), whereas Tropical Compression with (m=40) and (p=25) obtained
\begin{equation}
\mathrm{RMS}=0.391,
\qquad
\mathrm{HR@10}=0.770.
\end{equation}
On MovieLens 1M, Tropical Matrix Factorization with (r=40) obtained
\begin{equation}
\mathrm{RMS}=0.328,
\qquad
\mathrm{HR@10}=0.742,
\end{equation}
while Tropical Compression with (m=100) and (p=35) obtained
\begin{equation}
\mathrm{RMS}=0.327,
\qquad
\mathrm{HR@10}=0.743.
\end{equation}
For comparison, the regularized linear matrix-factorization baseline reported in the same experiment achieved HR@10 equal to (0.731).

These results indicate that the mixed tropical--linear model can provide competitive recommendation performance while retaining an interpretable representation in terms of latent item features and piecewise-linear user utility functions.

 \section{Conclusion}
This paper developed a unified tropical approximation framework centered on
the Tropical Inversion Problem (TIP). We showed that TIP provides a common
formulation for several problems of interest, including Bellman equations,
tropical matrix factorization, and convex piecewise-linear fitting. We derived
necessary conditions for exact solvability and established further results based
on geometric, probabilistic, order-theoretic, and combinatorial properties of the
mixed tropical-linear map. Since the general TIP is computationally hard, we
also developed exact enumeration methods and efficient approximation algorithms,
and investigated their numerical behavior.

Several questions remain open. In particular, a deeper understanding of the
geometric and combinatorial structure of TIP solution sets, as well as of the images
of mixed tropical-linear maps, could lead to sharper solvability conditions,
improved complexity bounds, and more efficient algorithms.
\appendix
\section{Reduction of Convex Piecewise-Linear Fitting to TIP: Matrices}
\label{app:pwl-tip}
 Define a matrix
$
\tilde{\mathbf A}_L
\in
\mathbb R^{Nm\times m(p+1)}$
and its product with $\mathbf{ \theta}$ as
\begin{equation}
\tilde{\mathbf A}_L
=
\begin{bmatrix}
\tilde{\mathbf x}_1^\top & 0 & \cdots & 0\\
0 & \tilde{\mathbf x}_1^\top & \cdots & 0\\
\vdots & \vdots & \ddots & \vdots\\
0 & 0 & \cdots & \tilde{\mathbf x}_1^\top\\[1mm]

\tilde{\mathbf x}_2^\top & 0 & \cdots & 0\\
0 & \tilde{\mathbf x}_2^\top & \cdots & 0\\
\vdots & \vdots & \ddots & \vdots\\
0 & 0 & \cdots & \tilde{\mathbf x}_2^\top\\

\vdots & \vdots & & \vdots\\

\tilde{\mathbf x}_N^\top & 0 & \cdots & 0\\
0 & \tilde{\mathbf x}_N^\top & \cdots & 0\\
\vdots & \vdots & \ddots & \vdots\\
0 & 0 & \cdots & \tilde{\mathbf x}_N^\top
\end{bmatrix}, \qquad 
\tilde{\mathbf A}_L\boldsymbol\theta
=\left[
\begin{matrix}
\tilde{\mathbf x}_1^\top\boldsymbol\theta_1\\
\vdots\\
\tilde{\mathbf x}_1^\top\boldsymbol\theta_m\\
\tilde{\mathbf x}_2^\top\boldsymbol\theta_1\\
\vdots\\
\tilde{\mathbf x}_2^\top\boldsymbol\theta_m\\
\vdots\\
\tilde{\mathbf x}_N^\top\boldsymbol\theta_1\\
\vdots\\
\tilde{\mathbf x}_N^\top\boldsymbol\theta_m
\end{matrix}\right],
\label{eq:appendix-AL}
\end{equation}
where $\tilde{\mathbf x}=[{\mathbf x}^T~1]^T$.
Each block row corresponding to sample \(k\) contains \(m\) rows, one
for each affine piece. 
Next, define the max-plus matrix
\begin{equation}\tilde{\mathbf A}_T
\in
\mathbb R_{\max}^{N\times Nm}, \qquad \text{ with}\qquad
[\tilde{\mathbf A}_T]_{k,(k'-1)m+j}
=
\begin{cases}
0, & k'=k,\\
-\infty, & k'\neq k,
\end{cases}
\qquad
j=1,\ldots,m.
\label{eq:appendix-AT-entry}
\end{equation}
Equivalently,
\[
\tilde{\mathbf A}_T
=
\begin{bmatrix}
\mathbf 0_{1\times m}
&
-\boldsymbol\infty
&
\cdots
&
-\boldsymbol\infty
\\
-\boldsymbol\infty
&
\mathbf 0_{1\times m}
&
\cdots
&
-\boldsymbol\infty
\\
\vdots
&
\vdots
&
\ddots
&
\vdots
\\
-\boldsymbol\infty
&
-\boldsymbol\infty
&
\cdots
&
\mathbf 0_{1\times m}
\end{bmatrix},
\label{eq:appendix-AT}
\]
where each block has length \(m\).
By construction,
\begin{align}
\left[
\tilde{\mathbf A}_T
\boxplus
\left(
\tilde{\mathbf A}_L\boldsymbol\theta
\right)
\right]_k
&=
\max_{j=1,\ldots,m}
\tilde{\mathbf x}_k^\top\boldsymbol\theta_j
=
\max_{j=1,\ldots,m}
\left\{
\mathbf a_j^\top\mathbf x_k+b_j
\right\}
\end{align}

Finally, defining
$\mathbf y
=\left[
\begin{matrix}
y_1&\dots&y_N
\end{matrix}\right]^T$,
the TIP formulation becomes exactly the convex piecewise-linear fitting problem

\section{Reduction of Tropical Matrix Factorization to TIP}
\label{app:tmf-tip}

Consider the Tropical Matrix Factorization problem
\begin{equation}
\min_{\mathbf C,\mathbf D}
\left\|
\mathbf B-\mathbf C\boxplus\mathbf D
\right\|_F^2,
\label{eq:app-tmf}
\end{equation}
where
$
\mathbf B\in\mathbb R^{n\times p},
~
\mathbf C\in\mathbb R ^{n\times r},
~
\mathbf D\in\mathbb R ^{r\times p}.
$
The entries of the tropical product are
\[
[\mathbf C\boxplus\mathbf D]_{ij}
=
\max_{k=1,\ldots,r}
\left\{
C_{ik}+D_{kj}
\right\}.
\]

We show that problem~\eqref{eq:app-tmf} can be represented as a
Tropical Inversion Problem.
Define the vector of unknown parameters
\[
\mathbf x
:=
\begin{bmatrix}
\operatorname{vec}(\mathbf C)\\
\operatorname{vec}(\mathbf D)
\end{bmatrix}
\in\mathbb R^{nr+rp},
\]
and let
$
\mathbf y:=\operatorname{vec}(\mathbf B)
\in\mathbb R^{np}.
$

For each triple
$
(i,j,k),
~
i=1,\ldots,n,~
j=1,\ldots,p,~
k=1,\ldots,r,
$
define the scalar
$
z_{ijk}
:=
C_{ik}+D_{kj}.
$
Each \(z_{ijk}\) is an ordinary linear function of \(\mathbf x\).
Hence, there exists a matrix
$
\mathbf A_L
\in
\mathbb R^{npr\times(nr+rp)}
$
such that
$
\mathbf z
=
\mathbf A_L\mathbf x
$
contains all quantities \(z_{ijk}\).

More explicitly, the row of \(\mathbf A_L\) corresponding to
\((i,j,k)\) contains a \(1\) in the position of \(C_{ik}\), a \(1\)
in the position of \(D_{kj}\), and zeros elsewhere. Therefore,
\begin{equation}
[\mathbf A_L\mathbf x]_{(i,j,k)}
=
C_{ik}+D_{kj}.
\label{eq:app-tmf-linear}
\end{equation}

Next, define
$
\mathbf A_T
\in
\mathbb R_{\max}^{np\times npr}$
so that the row corresponding to the matrix entry \((i,j)\) selects
the \(r\) quantities associated with
$
(i,j,1),\ldots,(i,j,r).
$
In particular,
\begin{equation}
[\mathbf A_T]_{(i,j),(i',j',k)}
=
\begin{cases}
0, & i'=i,\ j'=j,\\
-\infty, & \text{otherwise}.
\end{cases}
\label{eq:app-tmf-tropical}
\end{equation}

It follows that
\begin{align}
\left[
\mathbf A_T\boxplus
(\mathbf A_L\mathbf x)
\right]_{(i,j)}
&=
\max_{k=1,\ldots,r}
[\mathbf A_L\mathbf x]_{(i,j,k)}
=
\max_{k=1,\ldots,r}
\left\{
C_{ik}+D_{kj}
\right\}
=
[\mathbf C\boxplus\mathbf D]_{ij}.
\end{align}
Thus,
$\mathbf A_T\boxplus(\mathbf A_L\mathbf x) =
\operatorname{vec}
\left(
\mathbf C\boxplus\mathbf D
\right).
$
Since
\[
\left\|
\mathbf B-\mathbf C\boxplus\mathbf D
\right\|_F^2
=
\left\|
\operatorname{vec}(\mathbf B)
-
\operatorname{vec}(\mathbf C\boxplus\mathbf D)
\right\|_2^2,
\]
problem~\eqref{eq:app-tmf} becomes
\begin{equation}
\min_{\mathbf x}
\left\|
\mathbf y-
\mathbf A_T\boxplus(\mathbf A_L\mathbf x)
\right\|_2^2.
\label{eq:app-tmf-tip}
\end{equation}

Therefore, Tropical Matrix Factorization is a special case of the
Tropical Inversion Problem.

\section{Proof of Proposition \ref{prop:probabilistic-sufficient}}
\label{AP:Wendel}
Without loss of generality, after a permutation of the coordinates,
write
$
J=\{1,\ldots,k\},
$ $k:=|J|,
$
and therefore \(q=m-k\).
Let
$P_J:\mathbb R^m\to\mathbb R^k$, 
with $
P_J\mathbf z=\mathbf z_J,
$
be the coordinate projection onto the coordinates indexed by \(J\).
Since \(V\) is a  \(d\)-dimensional subspace distributed uniformly and \(d>k\),
it is in general position with respect to \(\ker P_J\) with probability
one. Hence
$
\operatorname{rank}(P_J|_V)=k
$
almost surely. In particular, for the prescribed vector
\(\hat{\mathbf z}_J\in\mathbb R^k\), there exists almost surely
some \(\mathbf z^0\in V\) satisfying
$\mathbf z^0_J=\hat{\mathbf z}_J$.

Consider now the linear space of directions in \(V\) that leave these
coordinates unchanged:
\[
W
:=
V\cap\ker P_J
=
\{\mathbf h\in V:\mathbf h_J=\mathbf 0\}.
\]
By the rank-nullity theorem,
$\dim W=d-k$ almost surely.

Identifying
$\ker P_J
\simeq
\mathbb R^q
$
through the free coordinates \(J^c\), \(W\) is a
\((d-k)\)-dimensional random subspace of \(\mathbb R^q\). Its
codimension in \(\mathbb R^q\) is
$
q-(d-k)
=
(m-k)-(d-k)
=
m-d
=
r.
$
Moreover, by the rotational invariance of the uniform (Haar) measure, the induced distribution of \(W\) on
\(\operatorname{Gr}(d-k,q)\) is Haar-invariant.

Define the event
$
\mathcal E_J
:=
\left\{
W\cap(-\mathbb R_{++}^{q})\neq\varnothing
\right\}.$
We first show that
$
\mathcal E_J
\subseteq
\{V\cap F_J\neq\varnothing\}.
$
Indeed, suppose that \(\mathcal E_J\) occurs. Then there exists
\(\mathbf h\in W\) such that
\[
h_i<0,
\qquad i\in J^c.
\]
Since \(\mathbf h_J=\mathbf 0\), the ray $\mathbf z(t):=\mathbf z^0+t\mathbf h$, $t\geq0,$
satisfies $z_j(t)=\hat z_j$, $j\in J$.
Furthermore, for every \(i\in J^c\),
$
z_i(t)=z_i^0+t h_i\longrightarrow-\infty
,$ as $t\to\infty$. Therefore there exists \(t^\star<\infty\) such that
$z_i(t^\star)\leq\hat z_i$, $ i\in J^c$.
Thus
$ \mathbf z(t^\star)\in V\cap F_J$.
Consequently,
\[
\mathbb P(V\cap F_J\neq\varnothing)
\geq
\mathbb P(\mathcal E_J).
\]

It remains to evaluate \(\mathbb P(\mathcal E_J)\).
A uniformly distributed codimension-\(r\) subspace of \(\mathbb R^q\) may be
represented, in distribution, as
$
W=\ker \mathbf B,
$
where
$
\mathbf B\in\mathbb R^{r\times q}
$
has independent standard Gaussian entries. Denote its columns by
$
\mathbf b_1,\ldots,\mathbf b_q\in\mathbb R^r.
$
Then
$
W\cap\mathbb R_{++}^{q}\neq\varnothing
$
if and only if there exists
\(\boldsymbol\lambda\in\mathbb R_{++}^{q}\) such that
\[
\sum_{i=1}^q\lambda_i\mathbf b_i=\mathbf 0.
\]
After normalizing the coefficients so that
\(\sum_i\lambda_i=1\), this is equivalent, almost surely, to
$
\mathbf 0
\in
\operatorname{conv}
\{\mathbf b_1,\ldots,\mathbf b_q\}
$. 
The same probability is obtained for the negative orthant by symmetry.

Since the columns of \(\mathbf B\) are independent, centrally symmetric,
and in general position almost surely, Wendel's theorem gives
\[
\mathbb P(\mathcal E_J)
=
1-
2^{-(q-1)}
\sum_{\ell=0}^{r-1}
\binom{q-1}{\ell}.
\]
Combining the two relations yields the result.

\begin{remark}
The proof closely follows \cite{morrison2010probability}, which examines the probability that a random subspace contains a positive vector. 
\end{remark}

\section{Convex Hull Fact}
\label{lem:hyperplane-convex-hull}

\begin{lemma}[Hyperplane intersection with a convex hull of convex sets]

Let
\(\{C_\alpha\}_{\alpha\in\mathcal A}\) be a family of convex sets with a point in common. 
Let \(V\subset\mathbb R^m\) be a linear subspace of codimension one.
Then
\[
V\cap
\operatorname{conv}\left(
\bigcup_{\alpha\in\mathcal A}C_\alpha
\right)
\neq\emptyset \iff V\cap C_\alpha\neq\emptyset \text{  for at least one \(\alpha\in\mathcal A\).}
\]

\end{lemma}

\begin{proof}
Since \(V=\ker \ell\) for some nonzero linear functional \(\ell\), if every \(C_\alpha\) avoids \(V\), then all \(C_\alpha\) lie in the same open half-space determined by \(V\); hence so does their convex hull.
\end{proof}

\bibliographystyle{elsarticle-harv}
\bibliography{cas-refs}

\end{document}